\documentclass{amsart}
\usepackage{graphicx, amsmath, amssymb, amsthm, amscd}
\usepackage{enumerate}

\usepackage{mathrsfs}
\usepackage{comment}
\usepackage{epsf}
\usepackage{pgfplots}

\usepackage{hyperref}

\pgfplotsset{compat=1.15}
\usepackage{mathrsfs}
\usetikzlibrary{arrows}
\definecolor{ffqqqq}{rgb}{1,0,0}

\newtheorem{thm}{Theorem}[section]
\newtheorem{thmx}{Theorem}

\newtheorem{cor}[thm]{Corollary}
\newtheorem{lem}[thm]{Lemma}

\newtheorem{prop}[thm]{Proposition}

\theoremstyle{definition} 
\newtheorem{defn}[thm]{Definition}
\newtheorem{rem}[thm]{Remark}
\newtheorem{exmp}[thm]{Example}

\newcommand{\N}{\mathbb{N}}

\newcommand{\Z}{\mathbb{Z}}
\newcommand{\Q}{\mathbb{Q}}
\newcommand{\R}{\mathbb{R}}
\newcommand{\F}{\mathcal{F}}

\renewcommand{\H}{\mathcal{H}}
\newcommand{\B}{\mathcal{B}}
\newcommand{\D}{\mathcal{D}}
\newcommand{\C}{\mathsf{C}}
\newcommand{\cubeinter}{\mathcal{I}}
\DeclareMathOperator{\cubebd}{Bd}
\usepackage{mathrsfs}

\newcommand{\eps}{\varepsilon}

\newcommand{\cl}[1]{\overline{#1}}

\newcommand{\Surj}{\mathsf{S}}

\newcommand{\htop}{\text{h}_{\text{top}}}
\newcommand{\UM}{\mathrm{UM}}

\newcommand{\CT}{\mathsf{CT}}

\newcommand{\LEO}{\mathsf{LEO}}

\newcommand{\LC}{\mathsf{LC}}
\newcommand{\M}{\mathrm{M}}

\DeclareMathOperator{\ord}{ord}

\newtheoremstyle{claimstyle}
  {}{}{}{}{\bfseries}{.}{ }{\thmnote{#3}}
\theoremstyle{claimstyle}
\newtheorem*{claim*}{Claim}

\newcounter{claimcounter}[thm]
\renewcommand{\theclaimcounter}{\Alph{claimcounter}}

\newenvironment{claim}{
  \refstepcounter{claimcounter}
  \begin{claim*}[Claim \theclaimcounter]
}{
  \end{claim*}

}

\newenvironment{proofofclaim}{
  \par\noindent\underline{Proof of Claim \theclaimcounter:}\space
}{
  \hfill$\blacktriangle$\par\medskip
}

\DeclareMathOperator{\inter}{int}
\DeclareMathOperator{\diam}{diam}
\DeclareMathOperator{\dist}{dist}
\DeclareMathOperator{\mesh}{mesh}

\DeclareMathOperator{\id}{id}

\DeclareMathOperator{\Br}{Br}
\DeclareMathOperator{\End}{End}

\numberwithin{equation}{section}
\title[Topological exactness is generic]{Topological exactness is generic 
among chain transitive maps}

	\author[K.\ Karasov\'a]{Kl\'ara Karasov\'a}
	\author[M.\ Kowalewski]{Micha\l{}~Kowalewski}
	\author[P.\ Oprocha]{Piotr Oprocha}

\address[K. Karasov\'a]{Charles University, Faculty of Mathematics and Physics
}
\email{karasova@karlin.mff.cuni.cz}
\address[M. Kowalewski]{AGH University of Krakow, Faculty of Applied Mathematics,
al.\ Mickiewicza 30, 30-059 Krak\'ow, Poland.}
\email{kowalewski@agh.edu.pl}

 \address[P.\ Oprocha]{
Centre of Excellence IT4Innovations - Institute for Research and Applications of Fuzzy Modeling, University of Ostrava, 30. dubna 22, 701 03 Ostrava 1, Czech Republic}
\email{piotr.oprocha@osu.cz}

\begin{document}
\begin{abstract}
We prove that, for every almost manifold $X$, topologically exact maps form a residual subset of the space of chain transitive continuous self-maps of $X$ endowed with the topology of uniform convergence. Moreover, a typical map in this space has infinite topological entropy, and its upper metric mean dimension is at least the dimension of $X$, with equality for compact Riemannian manifolds. Almost manifolds form a class of Peano continua that includes all compact connected manifolds of positive dimension, with or without boundary, and all finite, nondegenerate, topological graphs. We show that this class is closed under finite products and that a nondegenerate dendrite is an almost manifold if and only if its set of endpoints is closed.
\end{abstract}
\maketitle

\section{Introduction}

A continuous self-map $f$ of a compact metric space $X$ is \emph{topologically exact}, or simply \emph{exact}, if for every nonempty open set $U\subseteq X$ there is $n\in\N$ with $f^{n}(U)=X$. We denote the set of such maps by $\LEO(X)$, as exact maps are also called locally eventually onto. Exactness is one of the strongest forms of topological transitivity and implies topological mixing; see \cite{AkinAuslanderNagar2016} for a comparison of such notions (the property called exact there is weaker). An exact map with a dense set of periodic points is called \emph{exact Devaney chaotic} \cite{KwietniakMisiurewicz2005}.

For a given space $X$, one may ask whether exact maps exist and whether they are typical. Existence on Peano continua was established in several steps. The construction of Agronsky and Ceder \cite{AgronskyCeder} yields exact maps on every finite-dimensional Peano continuum (see \cite{chaospeanocontinua}), \v{S}pitalsk\'y constructed exact Devaney chaotic maps with finite entropy and the specification property on every nondegenerate totally regular continuum \cite{Spitalsky2014}, and Karasov\'a and Vejnar proved that every Peano continuum admits an exact Devaney chaotic map \cite[Theorem~12]{chaospeanocontinua}.

Whether exact maps are typical depends on which space of maps we consider. In the space $\C(X)$ of all continuous self-maps of $X$ with the uniform metric, this is generally not the case: no orbit of a typical interval map is dense in a subinterval \cite{AgronskyBrucknerLaczkovich1989}, and on compact manifolds the
$\omega$-limit set of a typical point under a typical map is a Cantor set of Hausdorff dimension zero \cite{Lehning1995,Bernardes2006}. We therefore work in the space $\CT(X)$ of chain transitive maps, which is closed in $\C(X)$, hence a Baire space, and contains all transitive maps.

Karasov\'a and Vejnar \cite{chaospeanocontinua} studied $\CT(X)$ for Peano continua $X$ in which the maps that are locally constant on a dense open set, denoted $\LC(X)$, form a dense subset of $\C(X)$. This holds for one-dimensional Peano continua and for connected absolute neighbourhood retracts \cite[Theorem~10]{chaospeanocontinua}, and also for the almost manifolds introduced below (Proposition~\ref{almostmanifold->LC}). For such nondegenerate $X$, the set $\CT(X)$ is nowhere dense in $\C(X)$
\cite[Proposition~7]{chaospeanocontinua}, exact Devaney chaotic maps are dense in $\CT(X)$ \cite[Theorem~13]{chaospeanocontinua}, and a typical map in $\CT(X)$ is mixing \cite[Theorem~15]{chaospeanocontinua}. This does not imply that $\LEO(X)$ is residual in $\CT(X)$: a dense set may be of the first category, and mixing does not imply exactness, since every nondegenerate Peano continuum admits a \emph{pure mixing} map, that is, a mixing map which is not exact \cite{puremixing}.

To our knowledge, genericity of exactness has so far been proved only in dimension one. Bobok and Troubetzkoy \cite{BobokTroubetzkoy20} showed that a typical continuous interval map preserving the Lebesgue measure is exact, and Bobok, \v{C}in\v{c}, Oprocha and Troubetzkoy found an open dense set of exact maps among the Lebesgue measure-preserving circle maps \cite{BCOT24}; see \cite{BCOTsurvey} for a survey. Without a prescribed measure, the same authors proved that exact maps form a residual subset of the closure of the set of interval maps with dense periodic points \cite[Corollary~5.6]{BCOTdensePer}. This closure consists of the maps for which every point is chain recurrent \cite[Theorem~3.1]{BCOTdensePer}. On a continuum this is equivalent to chain transitivity \cite[Corollary~14]{chain_mixing}, so the closure equals $\CT([0,1])$, and the case $X=[0,1]$ of the first assertion of Theorem~\ref{thm:A} below is contained in~\cite{BCOTdensePer}.

We extend this result to a class of spaces of arbitrary dimension, which we call \emph{almost manifolds} (Definition~\ref{defn:almost_manifold}). These are Peano continua $X$ such that, for some $d\in\N$, the points with a neighbourhood homeomorphic to $(0,1)^d$ form a dense set $\M_d(X)$, and the identity can be uniformly approximated by maps into a larger set $\UM_d(X)$ (see Definition~\ref{defn:M_UM}). Each almost manifold $X$ is endowed with a convex metric. Branch points of graphs belong to $\UM_1$, while endpoints of graphs and boundary points of manifolds do not.
\begin{thmx}\label{thm:A}
	Let $X$ be an almost $d$-manifold. Then:
    \begin{enumerate}
        \item  $\LEO(X)$ is residual in $\CT(X)$.
        \item There is a dense $G_\delta$ set $\mathcal R\subset \LEO(X)$ such that if we denote
    	$$
    	\alpha(X):=\inf\{\underline{\dim}_{\mathrm B}(U):\ U\subset X \text{ nonempty open}\}
    	$$
    	then for every $f\in\mathcal R$ we have:
        \begin{enumerate}
            \item 	$\overline{\mathrm{mdim}_{M}}(X,f)\geq\alpha(X)\geq d$ and as a consequence $\htop(f)=\infty$.
            \item 
            If additionally $\alpha(X)=\overline{\dim}_{\mathrm B}X$, then
            	$\overline{\mathrm{mdim}_{M}}(X,f)=\alpha(X)$.
        \end{enumerate}
    \end{enumerate}
\end{thmx}
Similar conditions, requiring all nonempty open subsets to have the same box dimension as the space, appear in \cite[Theorem~D]{CarvalhoPessilVarandas2024}.

Almost manifolds include all compact connected manifolds of positive dimension, with or without boundary (Proposition~\ref{prop:manifolds_are_am}), all nondegenerate finite topological graphs (Proposition~\ref{prop:graphs_are_am}), and exactly those nondegenerate dendrites whose set of endpoints is closed (Theorem~\ref{thm:dendrite-equivalences}), a class studied by Ar\'evalo, Charatonik, Pellicer Covarrubias and Sim\'on \cite{ACPS}. Finite products of almost manifolds are almost manifolds (Proposition~\ref{prop:product-almost-manifolds}). If $X$ is an almost $1$-manifold, then a typical map in $\CT(X)$ is exact Devaney chaotic, because such $X$ contains a free interval and, by a result of Dirb\'ak, Snoha and \v{S}pitalsk\'y \cite{DirbakSnohaSpitalsky2013}, every exact map of a continuum with a free interval has a dense set of periodic points.

The Riemannian distance on a compact connected Riemannian manifold of dimension $d$ is convex, and the manifold has upper box dimension $d$ (see e.g. \cite[\S3.1]{Falconer2003}). Hence Theorem~\ref{thm:A} gives the following corollary.
\begin{cor}
Let $X$ be a compact connected Riemannian manifold of dimension $d\geq1$, with or without boundary, equipped with its Riemannian distance. Then a typical $f\in\CT(X)$ is exact and satisfies
$\overline{\mathrm{mdim}_{M}}(X,f)=d$.
\end{cor}
Mixing and exactness differ already for interval and circle maps \cite{BargeMartin1987,CovenMulvey1986}; for such maps, the infimum of topological entropy over exact maps is even strictly smaller than over pure mixing maps \cite{HaranczykKwietniak2009}. Pure mixing maps have also been studied on graphs \cite{HaranczykKwietniakOprocha2014} and on the Gehman dendrite, where they realize every entropy in $(0,\infty]$ \cite{KwietniakOprochaTomaszewski2026} (see also \cite{OprochaTomaszewski2025}). More generally, exactness does not require large entropy: exact Devaney chaotic maps of arbitrarily small entropy exist on every totally regular continuum with a nonseparating free arc \cite{Spitalsky2013} and on dendrites such as the Gehman dendrite \cite{Spitalsky2015}, and a transitive dendrite map may even have zero entropy \cite{ByszewskiFalniowskiKwietniak2017}. Typical maps, by contrast, tend to have infinite entropy. This holds for homeomorphisms of closed smooth manifolds of dimension at least two \cite{Yano80}, which are never exact, for continuous self-maps of a convex body in a finite-dimensional normed space \cite[Theorem~4.1]{Shi_Xing}, and for interval maps preserving the Lebesgue measure \cite{BobokTroubetzkoy20}. Closest to our setting, a typical map in $\CT([0,1])$ has infinite entropy \cite[Proposition~5.23]{BCOTdensePer}. By Theorem~\ref{thm:A}, the same holds in $\CT(X)$ for every almost manifold $X$.

Since typical maps have infinite entropy, it is natural to compare them by metric mean dimension. Carvalho, Rodrigues and Varandas \cite{CarvalhoRodriguesVarandas22} proved that typical homeomorphisms of closed manifolds of dimension at least two and typical interval maps have upper metric mean dimension equal to the topological dimension of
the space, and Acevedo \cite{Acevedo2022} proved the same for continuous self-maps of compact Riemannian manifolds. Theorem~\ref{thm:A} gives the analogue for chain transitive maps.

We also show that a typical map in $\CT([0,1])$ has lower metric mean dimension $0$ (Proposition~\ref{prop:interval-mdim}), and that $\alpha(X)$ cannot be replaced by $\underline{\dim}_{\mathrm B}X$: the Gehman dendrite admits a convex metric of box dimension $2$ with $\alpha(X)=1$ (Example~\ref{ex:dendrite-box-mdim}). Finally, $\alpha(X)$ can be larger than $d$: for a compact Heisenberg manifold with the Carnot--Carath\'eodory metric, typical maps have upper metric mean dimension $4>3=d$ (Example~\ref{ex:heisenberg-mdim}).

The proof of Theorem~\ref{thm:A} is based on covering relations that persist under small perturbations. Shi and Xing \cite{Shi_Xing} observed that a homeomorphism between $d$-cells stably covers every compact subset of the image of the interior. A point of $\UM_d(X)$ has a neighbourhood covered by finitely many $d$-cells, and for each of these cells the whole neighbourhood embeds into a finite union of $d$-dimensional linear subspaces so that the cell is mapped into one of them (Definition~\ref{defn:M_UM}). This allows the cells to stably cover a neighbourhood of a branch point (Lemma~\ref{keyproperty}). Given a chain transitive map, we first approximate it by a map that is locally constant on a dense open set (Proposition~\ref{almostmanifold->LC}, based on a shrinking theorem for null decompositions \cite{MeierOrsonRay2023}). We then redefine it on the pieces of a fine cover obtained from Bing's partitioning theorem
\cite{bing_partitioning}, so that persistent covering relations, following the chains of the original map, lead from every piece to every other piece in a bounded number of steps. The approximation condition in Definition~\ref{defn:almost_manifold} lets us map a neighbourhood of the exceptional set $X\setminus\UM_d(X)$, for instance the boundary of a manifold or the endpoints of a graph, into the region where these relations hold. A Baire category argument completes the proof. Similar finite approximations and local perturbations were used to show that shadowing is generic \cite{KoscielniakMazurOprochaPilarczyk2014,Meddaugh2021}.

Spaces with branching appear in smooth dynamics, for instance as branched manifolds carrying expanding attractors \cite{Williams1974} and in the geometric Lorenz attractor \cite{AfraimovichBykovShilnikov77,Guckenheimer76,GuckenheimerWilliams79,Williams79}; there the branching comes with a smooth or combinatorial structure that the maps must respect \cite[\S1]{Williams1974}, \cite{CooperMavrakisPatel2025}. Almost manifolds need no such structure. For example, the branched surface in Figure~\ref{fig:Md_examples_d2} is an almost $2$-manifold because it is homeomorphic to the product of a triod and an arc (Remark~\ref{cor:branched_surface}).

The paper is organized as follows. Section~\ref{sec:prelim} collects preliminaries, Section~\ref{sec:almost-manifolds} introduces almost manifolds and studies examples, and Section~\ref{sec:proof} contains the proof of Theorem~\ref{thm:A}, together with the examples mentioned above.

\section{Preliminaries}\label{sec:prelim}
Let $\Z$, $\N$, and $\N_0$ denote the integers, positive integers, and nonnegative integers, respectively.

A \textit{continuum} is a compact, connected, and metrizable topological space.  Finite topological graphs are understood to be connected and nondegenerate and their edge parametrizations are considered with respect to a compatible arc-length metric. For $A$ a subset of a metrizable space $X$, we denote by  $\inter A$, $\overline{A}$, and $\partial A$ its interior, closure, and boundary, respectively. We include the underlying space in the subscript if there is a risk of ambiguity, such as $\inter_X A$, $\partial_X A$.

 For a metric space $(X,\rho)$, we denote the open $\eps$-ball centred at $x \in X$ by $B_X(x,\eps) := \{y \in X \mid \rho(x,y) < \eps \}$ and the closed $\eps$-ball by $\overline{B}_X(x,\eps) := \{y \in X \mid \rho(x,y) \leq \eps \}$.
 The $\eps$-neighbourhood of a set $A \subset X$ is then given by $B_X(A,\eps) = \bigcup_{x \in A} B_X(x,\eps)$. We say that a subset $A \subset X$ is $\eps$-dense if $B_X(A,\eps)=X$. The diameter of a nonempty subset $A \subset X$ is defined as $\diam A = \sup_{x,y \in A} \rho(x,y)$. Given a finite cover $\mathcal{F}$ of a continuum $X$, its mesh is defined by $\mesh \mathcal{F} = \max_{F \in \mathcal{F}} \diam F$.

 The space of continuous functions between compact metric spaces $X$ and $Y$ is denoted by $\C(X,Y)$, abbreviated to $\C(X)$ when $Y=X$.  A  continuous injection $f \colon X \to Y$ is called an \textit{embedding}, while a \textit{homeomorphism} is a surjective embedding.  For metric spaces $(X,\rho_X)$ and $(Y,\rho_Y)$, the space $\C(X,Y)$  is equipped with the uniform metric $\rho_\infty(f,g)=\sup_{x\in X}\rho_Y(f(x),g(x))$. Recall that if $X$ is compact, $\C(X)$ forms a Baire space, that is, a countable intersection of dense open sets is again dense. In a Baire space $\mathcal Y$, we call any set containing such a countable intersection \textit{residual} or \textit{generic}, and say that a property $P$ is
\textit{typical in $\mathcal Y$} if the set of elements of $\mathcal Y$ satisfying $P$ is residual in $\mathcal Y$.

For continuous maps $h,g:K\to E$, where $K$ is a compact metric space and $(E,\|\cdot\|_E)$ is a normed space, we write
$$
\|h-g\|_E:=\sup_{x\in K}\|h(x)-g(x)\|_E,
$$
with $\|h-g\|_E=0$ when $K=\emptyset$. We omit the subscript $E$ when the norm is clear from the context.

 For a metric space $(X,\rho)$ and nonempty sets $A,B \subset X$ we will write  $\rho(A,B)=\inf \{ \rho(x,y)  ~|~ x \in A, y \in B\}$.

\subsection{Topological dynamics}

A \textit{(topological) dynamical system} consists of a metric (or metrizable) space $X$ equipped with a continuous map $T \colon X \to X$. Iterates of the map are defined recursively as $T^n = T \circ T^{n-1}$ for $n > 0$, with the convention that $T^0 = \id_X$. The forward trajectory, or \textit{orbit}, of a point $x \in X$ is the set $\{x, T(x), T^2(x), \ldots\}$.

The system $(X,T)$ is called \textit{topologically exact}, or simply \textit{exact}, if for every nonempty open set $U \subset X$ there exists an integer $n \in \N$ such that $T^n(U) = X$. The set of all exact maps on $X$ is denoted by $\LEO(X)$.

 For $\eps>0$, an \textit{$\eps$-chain} of length $n$ from $x_0$ to $x_n$ is a sequence $(x_0,\dots,x_n)$ satisfying $\rho(T(x_i),x_{i+1})<\eps$ for $0\leq i<n$.  A system is said to be \textit{chain transitive} if for every $\eps>0$ and all $x,y\in X$ there is an $\eps$-chain from $x$ to $y$.  The system is called \textit{chain mixing} if for every  $\eps>0$ there is  an integer $N\in\N$ such that, for every $n\geq N$ and every  pair $x,y\in X$,
there is an $\eps$-chain from $x$ to $y$ of length $n$.  For maps on continua, the properties of chain transitivity and chain mixing are equivalent (see \cite[Corollary 14]{chain_mixing}).

Write $\Surj(X):=\{f\in\C(X):f(X)=X\}$ for the continuous surjections of $X$. The collection of all chain transitive self-maps on $X$ is written as $\CT(X)$. If $X$ is a nondegenerate compact metric space, then $\CT(X)$ is a closed proper subset of $\C(X)$, hence a Baire space, so it makes sense to speak of typical maps in $\CT(X)$.

Let $X$ be a compact metric space and $T\in\C(X)$. For $n\in\N$ and $\eps>0$, a set $E\subset X$ is called \textit{$(n,\eps)$-separated} if for any distinct $x,y\in E$ there is $0\leq i<n$ with $\rho(T^i(x),T^i(y))>\eps$. Denote by $s_n(\eps)$ the maximal cardinality of an $(n,\eps)$-separated set.  Put
$$
h(T,\eps):=\limsup_{n\to\infty}\frac{1}{n}\log s_n(\eps).
$$
The \textit{topological entropy} of $T$ is
$$
\htop(T)=\lim_{\eps\to0}{h(T,\eps)}\in[0,\infty].
$$
The reader is referred to \cite[Chapter~7]{Walters1982} for a more detailed treatment of this topic.

The \emph{lower} and \emph{upper metric mean dimensions} are, respectively,
$$
\underline{\mathrm{mdim}_{M}}(X,T):=\liminf_{\eps\to0}\frac{h(T,\eps)}{|\log \eps|},
\qquad
\overline{\mathrm{mdim}_{M}}(X,T):=\limsup_{\eps\to0}\frac{h(T,\eps)}{|\log \eps|}.
$$

Metric mean dimension was introduced in \cite{LindenstraussWeiss2000}; its typical values were determined in several settings, see e.g. \cite{CarvalhoRodriguesVarandas22}.

For a nonempty subset $A\subset X$, let $N(A,\eps)$ be the least cardinality of a relatively open cover of $A$ of mesh less than $\eps$. The \textit{lower} and \emph{upper box dimension} are, respectively
$$
\underline{\dim}_{\mathrm B}A:=\liminf_{\eps\to0}\frac{\log N(A,\eps)}{|\log \eps|},
\qquad
\overline{\dim}_{\mathrm B}A:=\limsup_{\eps\to0}\frac{\log N(A,\eps)}{|\log \eps|}.
$$
Since $s_n(\eps)\leq N(X,\eps)^n$, we always have $\overline{\mathrm{mdim}_{M}}(X,T)\leq\overline{\dim}_{\mathrm B}X$.

\subsection{Peano continua}

Recall that a \textit{Peano space} is a locally connected metrizable space. A \textit{Peano continuum} is a locally connected continuum. Note that the connected components of any Peano space are always open.

There are several interesting and nontrivial characterizations of Peano continua. For example, a metrizable space $X$ is a Peano continuum if and only if there is a continuous surjection $f:[0,1]\to X$ \cite[Theorem 8.18]{nadler}. Further, a continuum $X$ is a Peano continuum if and only if whenever $K\subset U\subset X$ are a closed and an open set, respectively, then all but finitely many connected components of $X\setminus K$ are contained in $U$~\cite[Exercise 8.34]{nadler}.

A metric $\rho$ on a space $X$ is called \textit{convex} if for every $x,y\in X$ there is a distance-preserving map $e \colon [0,\rho(x,y)]\to X$ such that $x,y\in e([0,\rho(x,y)])$. If a metric space is equipped with a convex metric,  open and closed  balls $B_X(x,\varepsilon), \overline{B}_X(x,\varepsilon)$ are connected for every $x\in X$ and every $\varepsilon>0$. The following result establishes the existence of convex metrics (see \cite[Theorem~8]{bing_partitioning}).

\begin{thm}\label{convexmetrics}
    Every Peano continuum admits a compatible convex metric.
\end{thm}
 Recall, that as a convention, we always fix a compatible convex metric on each Peano continuum. Further, we recall an extended version of \cite[Proposition~3]{chaospeanocontinua} (see also \cite[Theorem 2.2]{puremixing}):
\begin{prop}\label{cor:cover_disjoint_int}
    For every Peano 
    continuum $X$ and every $\varepsilon>0$ there exists a finite cover $\F$ of $X$ by Peano continua with nonempty pairwise disjoint interiors such that $\mesh\F<\varepsilon$ and each $F\in\F$ is the closure of its interior.
\end{prop}

\begin{rem}\label{rem:cover_disjoint_int}
If $X$ is a nondegenerate continuum, then all elements of the resulting cover $\F$ in Proposition \ref{cor:cover_disjoint_int} are nondegenerate continua. Moreover, $\inter F\cap F'=\emptyset$ for distinct $F,F'\in\F$, since $\inter F$ is open, does not intersect $\inter F'$ and $F'=\cl{\inter F'}$. Moreover, every point $x$ of a Peano continuum $X$ has arbitrarily small neighbourhoods which are Peano continua: if $\F$ is as in Proposition~\ref{cor:cover_disjoint_int}, then $\bigcup\{F\in\F:x\in F\}$ is a Peano continuum of diameter at most $2\mesh\F$ containing the open set $X\setminus\bigcup\{F\in\F:x\notin F\}\ni x$.
\end{rem}

Let $X$ be a topological space and $x\in X$. Following Menger and Urysohn, given a cardinal $\kappa$ we write $\ord x\leq\kappa$ if the open neighbourhoods $U$ of $x$ with $|\partial U|\leq\kappa$ form a neighbourhood basis at $x$, and we call the least such cardinal the \textit{order} of $x$ in $X$, denoted $\ord x$. Points of order $1$ are called \textit{endpoints} of $X$ and points of order at least $3$ are called \textit{branch points}. We denote by $\End(X)$ and $\Br(X)$ the sets of endpoints and branch points, respectively.

\begin{defn}\label{def:star}
For $k\in\N$ we call a \textit{$k$-star}, or a simple $k$-od, any space homeomorphic to
$$
\bigcup_{j=1}^{k}\{tu_j |\ t\in[0,1]\}\subset\R^2,
$$
where $u_1,\dots,u_k$ are pairwise distinct unit vectors, and we call the point corresponding to the origin the \textit{vertex}. Thus a $1$-star is an arc with the vertex as an endpoint and a $2$-star is an arc with the vertex in its interior.
\end{defn}

A \textit{dendrite} is a Peano continuum containing no simple closed curve. We shall use the following standard properties of a dendrite $D$, for which we refer to \cite[Chapter X]{nadler}.

\begin{enumerate}[(D1)]
\item $D$ is uniquely arcwise connected and we denote by $[x,y]$ the arc joining $x$ and $y$. Every subcontinuum of $D$ is a dendrite, and so is the closure of every connected open subset of $D$.
\item For every $x\in D$ the order of $x$ is the number of components of $D\setminus\{x\}$. In particular, if  $D$  is nondegenerate, its cut points are exactly the points of $D\setminus\End(D)$.
\item Every nondegenerate dendrite has at least two endpoints, and a  nondegenerate dendrite without branch points is an arc.
\item Let $A\subset D$ be a subcontinuum. For every $\eta>0$ only finitely many components of $D\setminus A$ have diameter greater than $\eta$, and the closure of each of them meets $A$ in exactly one point. Sending a point of $A$ to itself and a point of a component $V$ of $D\setminus A$ to the unique point of $\cl V\cap A$ defines a retraction of $D$ onto $A$, which we call the \textit{first point retraction}.
\end{enumerate}

It follows from (D1)--(D3) that a dendrite whose only branch point is a point $x$ of finite order $k$ is a $k$-star with vertex $x$: the $k$ components of $D\setminus\{x\}$ have closures without branch points, hence are arcs meeting only at $x$.

\subsection{Euclidean spaces and retracts}

We first recall the invariance of domain theorem together with basic facts about cubes, absolute retracts (ARs), and absolute neighbourhood retracts (ANRs). We also establish auxiliary results on finite configurations of finite-dimensional linear subspaces.

We will need the following result known as Invariance of Domain (see \cite[Theorem~2B.3]{hatcher}).
\begin{thm}\label{thm:invarianceofdomain}
	Let $U\subseteq\mathbb{R}^n$ be an open set and $f\colon U\to\mathbb{R}^n$ be an embedding. Then $f(U)$ is open in $\mathbb{R}^n$.
\end{thm}

\begin{cor}\label{cor:invarianceofdomain}
	Let $U\subseteq\mathbb{R}^n$ be a nonempty open set and $m<n$. Then no map $f\colon U\to\mathbb{R}^m$ is an embedding.

	In particular, if $n\neq m$, then no nonempty open subset of $\mathbb{R}^n$ is homeomorphic to an open subset of $\mathbb{R}^m$.
\end{cor}

\begin{defn}
	For $m\geq 1$, we call any set homeomorphic to $[0,1]^m$ an \textit{$m$-cell}. Given an $m$-cell $C$, we denote
	$$
	\cubeinter(C):=h((0,1)^m)
	\qquad\text{and}\qquad
	\cubebd(C):=C\setminus\cubeinter(C),
	$$
	where $h\colon[0,1]^m\to C$ is any homeomorphism. It follows from Theorem~\ref{thm:invarianceofdomain} that $\cubeinter(C)$ and $\cubebd(C)$ are well-defined, since $h((0,1)^m)$ does not depend on the choice of $h$. For a family $\mathcal{C}$ of cells, write
	$$
	\mathcal{I}(\mathcal{C}):=\{\mathcal{I}(C):C\in\mathcal{C}\}
    \qquad\text{and}\qquad
    \cubebd(\mathcal{C}):=\{\cubebd(C):C\in\mathcal{C}\}.
	$$
\end{defn}

\begin{defn}
	A space $R$ is called an \textit{absolute retract} (AR) if, for every normal space $X$, every closed set $A\subset X$, and every $f\in\C(A,R)$, there is $F\in\C(X,R)$ such that $F|_A=f$.
\end{defn}

\begin{defn}
	A compact space $R$ is called an \textit{absolute neighbourhood retract} (ANR) if, for every normal space $X$, every closed set $A\subset X$, and every $f\in\C(A,R)$, there exist an open neighbourhood $U$ of $A$ in $X$ and a map $F\in\C(U,R)$ such that $F|_A=f$.
\end{defn}

Recall that $m$-cells, $m\in\N$, as well as the Hilbert cube $[0,1]^\N$, are absolute retracts, and hence absolute neighbourhood retracts (see, for example, \cite[Chapter~V]{borsuk_retracts}). Furthermore, every continuum can be embedded into the Hilbert cube $[0,1]^\N$.

\begin{lem}\label{projection}
	Let $X$ be a normed space, let $\mathcal{L}$ be a finite family of finite-dimensional linear subspaces of $X$, and let $L_1\in\mathcal{L}$. Then, for every compact set $K\subset\bigcup\mathcal{L}$, there exists a continuous map $p\colon K\to L_1$ such that
	$$
	p|_{L_1\cap K}=\id_{L_1\cap K}
	$$
	and
	$$
	p(L\cap K)\subset L
	\qquad\text{for every }L\in\mathcal{L}.
	$$
\end{lem}
\begin{proof}
	Put $A=K\cap L_1$ and define
	$$	\Phi(x)=
        \begin{cases}
			\{x\},&x\in A,\\[2mm]
			L_1\cap\displaystyle\bigcap_{\substack{L\in\mathcal L\\x\in L}}L,
			&x\in K\setminus A.
		\end{cases}
	$$
	Since $L_1$ is finite-dimensional, it is a Banach space, and the values of $\Phi$ are nonempty, closed and convex. We claim that $\Phi$ is lower semicontinuous. To see this, fixc any open set $U\subset L_1$ and let $V=\{x\in K: \Phi(x)\cap U\neq \emptyset\}$. Take any $x\in V$ and note that there is an open neighbourhood $W$ of $x$ in $K$ such that if $x\not\in L$ for some $L\in \mathcal L$ then $y\not\in L$ for any $y\in W$.

	If $x\notin A$, then $W\cap A=\emptyset$, since $L_1\in\mathcal L$. The choice of $W$ therefore gives $\Phi(x)\subset\Phi(y)$ for every $y\in W$, so $W\subset V$.

	If $x\in A$, then $\Phi(x)=\{x\}\subset U$, and the set  $\hat W=(W\setminus A)\cup (W\cap U)\ni x$ is open in $K$. For $y\in\hat W\cap A$, we have $\Phi(y)=\{y\}\subset U$. For $y\in\hat W\setminus A$, the choice of $W$ gives $x\in\Phi(y)$, so again $\Phi(y)\cap U\ne\emptyset$. Thus $\hat W\subset V$, proving that $V$ is open. Hence $\Phi$ is lower semicontinuous.

	Since $K$ is a (compact) metric space, Michael's selection theorem \cite[Theorem~1.1]{JayneRogers2002} gives a continuous map $p:K\to L_1$ with $p(x)\in\Phi(x)$, which has the required properties.
\end{proof}

\begin{lem}\label{lem:linearalgebra}
Let $(X, \|\cdot\|)$ be a normed space and $L_1, \dots, L_k$ finite-dimensional linear subspaces of $X$ such that $L_1 \not\subseteq L_2 \cup \dots \cup L_k$. Let $(K,\rho)$ be a compact metric space, $h: K \to  L_1$ an embedding, and  $F \subseteq \inter_{L_1} h(K)$ a compact set. Then there is $\varepsilon > 0$ such that for every $g\in\C(K, L_1 \cup \dots \cup L_k)$ satisfying $\|h - g\| < \varepsilon$ we have $g(K) \supseteq F$.
\end{lem}
\begin{proof}
If $F=\emptyset$, the conclusion holds for every $\varepsilon>0$. If $F\ne\emptyset$ and $\dim L_1=0$, the hypothesis $L_1\not\subseteq L_2\cup\cdots\cup L_k$ forces $k=1$. Then $K$ is a singleton and every map $g\colon K\to L_1$ has image $L_1=\{0\}\supseteq F$, so the conclusion is again immediate. Hence assume $F\ne\emptyset$ and $\dim L_1>0$. Since $h$ is an embedding, replacing $\rho$ by the compatible metric $\rho(x,y)=\|h(x)-h(y)\|$ does not change the assertion.

There is a set $U\subset L_1$ open in $L_1$ and satisfying $F\subset U\subset\cl{U} \subseteq \inter_{L_1} h(K)$. Since $\cl{U}$ is a compact subset of $\inter_{L_1} h(K)$ containing $F$, we may replace $F$ with a larger set and assume that $\cl{U}=F$, that is, $F$ is the closure of its interior. If the statement holds for this larger set, it also holds for the initial $F$.
Since $h^{-1}(F)$ is a closed subset of the open set $h^{-1}(\inter_{L_1} h(K))$ in $K$, we have $r_0 = \rho(h^{-1}(F), K\setminus[h^{-1}(\inter_{L_1} h(K))]) > 0. $ Let $$r = \min \{r_0, \dist(F,(L_1\setminus\inter_{L_1} h(K)))\} / 2 > 0$$ and note that $B_K(h^{-1}(F), r) \subseteq h^{-1}(\inter_{L_1} h(K))$ and $B_{L_1}(F, r) \subseteq \inter_{L_1} h(K)$.

As $h^{-1}$ is uniformly continuous on the compact set $h(K)$, there is $0<\delta <r$ such that if $\|x - y\| < \delta$ then $\rho(h^{-1}(x), h^{-1}(y)) < r$. Note that the set $K':=\cl{B_{L_1\cup \dots \cup L_k}(h(K), \delta)}$ is compact, therefore by Lemma \ref{projection} there is a continuous map $p:K'\to L_1$ satisfying $p|_{L_1\cap K'} = \id_{L_1\cap K'}$ and $p(L_i\cap K') \subseteq L_1 \cap L_i$ for $2 \le i \le k$.

Choose $0<\varepsilon<\delta$ such that for all $x,y\in K'$,
$$
\|x-y\|<\varepsilon\implies\|p(x)-p(y)\|<\delta.
$$
Let $g\in\C(K,L_1\cup\dots\cup L_k)$ satisfy $\|h-g\|<\varepsilon$. Then $g(K)\subset K'$, so $p\circ g$ is well-defined, and
$$
\|h(x)-pg(x)\|=\|ph(x)-pg(x)\|<\delta.
$$
Observe that $L_1\cap (L_2 \cup \dots \cup L_k)$ is closed and nowhere dense in $L_1$, hence we may fix $y_0 \in F\setminus( L_2 \cup \dots \cup L_k)$ and define $f: K \to K$ by $f(x) = h^{-1}(y_0 + h(x) - p g(x))$. To see that $f$ is well defined, note that for every $x\in K$ we have
 \begin{equation}
    \|(y_0 + h(x) - p g(x)) - y_0\|=\| h(x) - p g(x)\|<\delta, \label{deltaclose}
    \end{equation}
so
$$y_0 + h(x) - p g(x) \in B_{L_1}(y_0, \delta) \subseteq  B_{L_1}(F, r) \subseteq \inter_{L_1} h(K).
$$
Let $x_0 = h^{-1}(y_0)$. For any $x \in \overline{B}_K(x_0, r)$ we obtain by \eqref{deltaclose} and the choice of $\delta$
  $$\rho(f(x), x_0) = \rho(h^{-1}(y_0 + h(x) - p g(x)), h^{-1}(y_0)) < r,$$
meaning  $f(\overline{B}_K(x_0, r))\subset \overline{B}_K(x_0, r)$ and thus we may consider $f$ as a map $f: \overline{B}_K(x_0, r) \to \overline{B}_K(x_0, r)$.

Under $h$, the ball $\overline{B}_K(x_0,r)$ corresponds to the closed ball $\overline B_{L_1}(y_0,r)\subset h(K)$ in $L_1$. By the Brouwer fixed point theorem, $f$ has a fixed point $\hat{x}_0 \in \overline{B}_K(x_0, r)$. Thus
\begin{align*}
\hat{x}_0 &= h^{-1}(y_0 + h(\hat{x}_0) - p g(\hat{x}_0)) \\
h(\hat{x}_0) &= y_0 + h(\hat{x}_0) - p g(\hat{x}_0) \\
p g(\hat{x}_0) &= y_0.
\end{align*}
Finally, $p^{-1}(y_0)=\{y_0\}$ since $y_0 \notin L_2 \cup \dots \cup L_k$, implying $g(\hat{x}_0) = y_0$. Thus $g(K) \supseteq F \setminus (L_2 \cup \dots \cup L_k)$. Since $U\setminus(L_2 \cup \dots \cup L_k)$ is dense in $\cl{U}=F$ and $g(K)$ is compact, it follows that $g(K) \supseteq F$.
\end{proof}

\subsection{The class \texorpdfstring{$\LC$}{LC}}

Let $\LC(X,Y)$ denote the class of all maps $f\in\C(X,Y)$ for which there exists a dense subset $D\subseteq X$ such that for every $x\in D$ there is a neighbourhood $U$ of $x$ in $X$ on which $f$ is constant. When $X=Y$, we simply write $\LC(X)$. We say that a function $f:X\to Y$ is $\LC$ if there is $D\subset X$ open and dense in $X$ such that $f|_D$ is locally constant.

Clearly, $\LC(X,Y)$ contains all constant maps, but also nontrivial examples such as the Cantor ternary function (the Devil's staircase) when $X=Y=[0,1]$.

 We recall the following result from
\cite[Lemma~6]{chaospeanocontinua}.

\begin{lem}\label{LCXY}
Let $X, Y$ be nondegenerate Peano continua, $K_1,\dots, K_n\subsetneq X$ disjoint closed sets, and $y_1,\dots,y_n\in Y$. Then there exists a surjective map $f\in \LC(X,Y)$ satisfying $f(K_1)\subseteq \{y_1\}$, $\dots$, $f(K_n)\subseteq \{y_n\}$.
\end{lem}

 The following lemma extends the ANR case of \cite[Theorem~10]{chaospeanocontinua} and also allows the map to be kept fixed on a prescribed nowhere dense set.

\begin{lem}\label{ARdense->LC}
Let $X,Y$ be continua and denote by $R\subset X$ the set of all points $x\in X$ that have a neighbourhood in $X$ that is an absolute neighbourhood retract.

If $R$ is dense in $X$, then $\LC(X,Y)$ is dense in $\C(X,Y)$. In fact, more is true: for arbitrary $f\in\C(X,Y)$, $\varepsilon>0$ and $N\subset X$ nowhere dense there exists $g\in\LC(X,Y)$ such that $\rho_\infty(f,g)<\varepsilon$ and $g|_N=f|_N$.
\end{lem}

\begin{proof}
	Let $f\in\C(X,Y)$ and $\varepsilon>0$ be arbitrary. Replacing $N$ by its closure when necessary, we may assume it is  closed and nowhere dense. Let $\varepsilon_n:=2^{-n}\varepsilon$. Choose points $x_n\in R\setminus N$, $n\in\N$, such that $\{x_n:n\in\N\}$ is dense in $X$. We will find inductively maps $g_n\in\C(X,Y)$, $n\geq0$, and open sets $U_n\subseteq X$, $n\in\N$, satisfying for every $n\in\N$:
	\begin{enumerate}
		\item $x_n\in\cl{U_1}\cup\dots\cup\cl{U_n}$,
		\item $g_n|_N=g_{n-1}|_N$,
		\item $g_n|_{U_i}$ is constant for every $1\leq i\leq n$,
		\item $\rho_\infty(g_n,g_{n-1})<\varepsilon_n$.
	\end{enumerate}

Let $g_0=f$.Assume that we already have $g_n,U_1,\dots,U_n$. If every $x_m$ belongs to $\cl{U_1}\cup\dots\cup\cl{U_n}$, then $U_1\cup\dots\cup U_n$ is dense in $X$. Hence $g_n\in\LC(X,Y)$, $g_n|_N=f|_N$, and
		$$ \rho_\infty(f,g_n) \leq\sum_{j=1}^{n}\rho_\infty(g_{j-1},g_j) \leq\sum_{j=1}^{n}\varepsilon_j<\varepsilon. $$
In this case, take $g=g_n$ and stop the construction.

Otherwise, let $m\in\N$ be the least natural number satisfying $x_m\notin\cl{U_1}\cup\dots\cup\cl{U_n}$. There is an absolute neighbourhood retract $R'\subseteq X$	satisfying $x_m\in\inter_X R'$, since $x_m\in R$.	Denote by $Q:=[0,1]^\N$ the Hilbert cube. We may assume $Q\supset R'$, since $R'$ embeds into $Q$. Since $R'$ is an ANR, there is a neighbourhood $V\subset Q$ of $R'$ and a retraction $r:V\to R'$.

Pick $W\subset V$ homeomorphic to $Q$, a neighbourhood of $x_m$ in $Q$, such that
    $$ (g_n\circ r)(W) \subset B_{Y}(g_n(x_m),\varepsilon_{n+1}/2). $$
Note that $W\cap R'$ is a neighbourhood of $x_m$ in $R'$ and thus also a neighbourhood of $x_m$ in $X$. Fix a compact neighbourhood $K$ of $x_m$ in $X$ satisfying
	$$ K\subset (W\cap R')\setminus (N\cup\cl{U_1}\cup\dots\cup\cl{U_n}), $$
and an open set $U_{n+1}\subseteq X$ satisfying
	$$ x_m\in U_{n+1}\subseteq\cl{U_{n+1}} \subseteq\inter_X K. $$

Since $W$ is an absolute retract, $K\subset W$ and $\cl{U_{n+1}}\subseteq\inter_X K$, there is a continuous map $g':K\to W$ such that $g'|_{\partial_X K}=\id_{\partial_X K}$ and $g'(U_{n+1})$ is a singleton. Denote by $g_{n+1}:X\to Y$ the map given by 
    $$ g_{n+1}|_K:=g_n\circ r\circ g',\qquad g_{n+1}|_{X\setminus\inter_X K} :=g_n|_{X\setminus\inter_X K}.$$
This map is well-defined and continuous since
	$$(g_n\circ r\circ g')|_{\partial_X K}=(g_n\circ r)|_{\partial_X K}=g_n|_{\partial_X K}.$$
Further, $g_{n+1}(U_{n+1})$ is a singleton.Thus:
	\begin{enumerate}
		\item $g_{n+1}$ equals $g_n$ on $X\setminus K\supseteq N\cup U_1\cup\dots\cup U_n$,
		\item $g_{n+1}$ is constant on $U_{n+1}$, an open neighbourhood of $x_m$ in $X$,
		\item both $g_n(K)$ and $g_{n+1}(K)$ are contained in $(g_n\circ r)(W)$, which is a compact subset of $B_{Y}(g_n(x_m),\varepsilon_{n+1}/2)$, hence
			$$\rho_\infty(g_n,g_{n+1}) \leq\diam((g_n\circ r)(W)) <\varepsilon_{n+1}.$$
	\end{enumerate}
By the choice of $m$, all points $x_1,\dots,x_m$ belong to $\cl{U_1}\cup\dots\cup\cl{U_{n+1}}$. The inductive hypothesis gives $m\geq n+1$, so the first required condition also holds at step $n+1$.

If the construction continues indefinitely, the sequence $g_n$ converges uniformly to some
	$g\in\C(X,Y)$, and
		$$ \rho_\infty(f,g) \leq\sum_{n=1}^{\infty}\rho_\infty(g_{n-1},g_n) <\sum_{n=1}^{\infty}\varepsilon_n =\varepsilon.$$
	Since $g_k$ is constant on $U_n$ for every $k\geq n$, the map $g$ is locally constant on the open set $U:=\bigcup_{n\in\N}U_n$. Moreover, $U$ is dense since
$$ \{x_n,\,n\in\N\}\subseteq \bigcup_{n\in\N} \cl{U_n}\subseteq \cl{\bigcup_{n\in\N} U_n}=\cl{U} $$
and therefore $X=\cl{U}$. Finally, $g_n|_N=g_0|_N=f|_N$ for every $n\in\N$ and thus $g|_N=f|_N$.
\end{proof}
 \section{Almost manifolds}\label{sec:almost-manifolds}

To prove that exactness is generic, we need covering relations that survive small perturbations. A continuous map $f \colon A \to X$ is said to \textit{stably cover} a set $K \subset f(A)$ if there exists $\varepsilon > 0$ such that $g(A) \supset K$ for every continuous map $g \colon A \to X$ satisfying $\rho_\infty(f, g) < \varepsilon$.

 Shi and Xing~\cite{Shi_Xing} showed that if $C, D$ are $d$-cells and $f \colon C \to D$ is a homeomorphism, then $f$ stably covers every compact set $K \subset f(\cubeinter(C))$. For a finite graph $G$, it follows that small neighbourhoods of points of degree two are stably covered by an embedded arc. Star neighbourhoods of branch points are stably covered by finitely many arcs mapped into $G$ simultaneously, while near an endpoint no such cover exists. Lemma~\ref{keyproperty} extends the result of Shi and Xing from homeomorphisms to embeddings into finite unions of linear subspaces.

\begin{lem}\label{keyproperty}
Let $(X,\rho)$ be a metric space, $d\in\N$ and $C$ a $d$-cell. Let $f:C\to X$ be an embedding  and $K\subseteq  f(\cubeinter(C))$ a compact set. Further, assume that there is $B$ a compact neighbourhood of $K$ in $X$ and a normed space $(\mathbb{L},\|\cdot\|)$, a finite family $\mathcal{L}$ of $d$-dimensional linear subspaces of $\mathbb{L}$, $L\in\mathcal{L}$ and an embedding $e:B\to\bigcup\mathcal{L}$ such that
$e(f(C))\subset L$. Then there is $\varepsilon>0$ such that for every continuous map $g:C\to X$ satisfying $\rho_\infty(f,g)<\varepsilon$ it holds that $g(C)\supseteq K$.
\end{lem}
We prove Lemma~\ref{keyproperty} after Lemma~\ref{lem:um1-local}. In the following definition, $\M_d(X)$ is the set of manifold points of $X$, and $\UM_d(X)$ is the set of points near which the hypotheses of Lemma~\ref{keyproperty} hold.

\begin{defn}\label{defn:M_UM}
    Let $d\in\N$ and $(X,\rho)$ be a metric space. We denote by $\M_d(X)$ the set of all points in $X$ that have a neighbourhood homeomorphic to $(0,1)^d$.

    Further, we denote by $\UM_d(X)$ the set of all points $x\in X$ that have a neighbourhood of the form $\bigcup\cubeinter(\mathcal{C})$, where $\mathcal{C}$ is a finite family of $d$-cells such that $x\in\cubeinter(C)$ for every $C\in\mathcal{C}$ and there exists a finite-dimensional normed space $(\mathbb{L}, \|\cdot\|)$ such that for every $C\in\mathcal{C}$ there is a finite family $\mathcal{L}_C$ of $d$-dimensional linear subspaces of $\mathbb{L}$, $L_C\in\mathcal{L}_C$ and an embedding $e_C:\bigcup \mathcal{C}\to\bigcup\mathcal{L}_C$ satisfying $e_C(C)\subset L_C$.
\end{defn}

Almost manifolds (Definition~\ref{defn:almost_manifold}) are Peano continua in which $\M_d(X)$ is dense and the identity can be uniformly approximated by maps into $\operatorname{UM}_d(X)$. Example~\ref{exmp:wedge_disks}, Proposition~\ref{prop:hawaiian_not_am} and Example~\ref{ex:W-Fomega} show that the second condition does not follow from the first.

\begin{figure}[ht]
            \centering
            \includegraphics[scale=0.25]{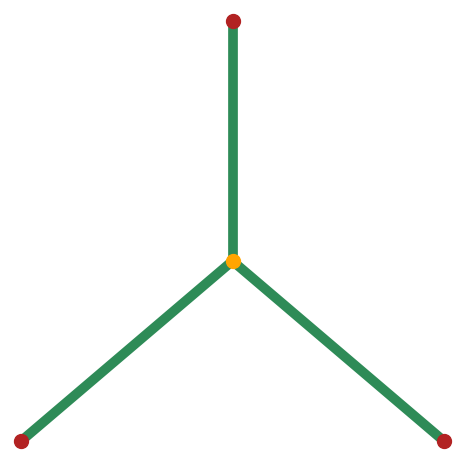}
            \includegraphics[scale=0.25]{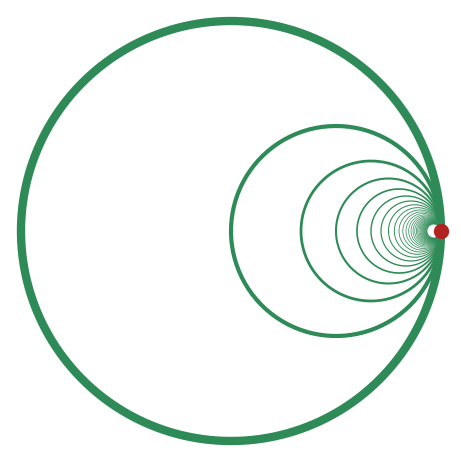}
            \includegraphics[scale=0.25]{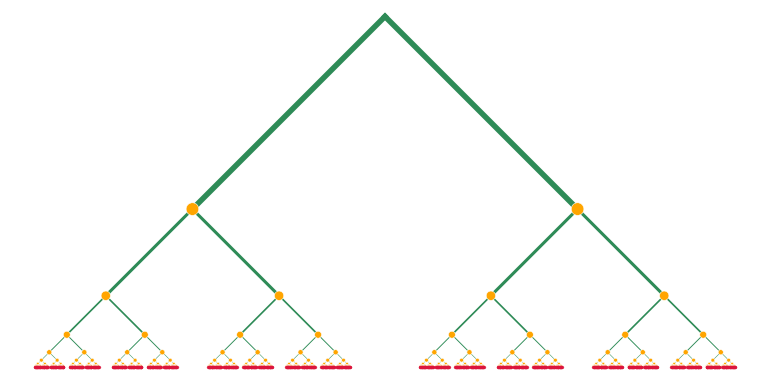}
            \caption{Examples of the sets $\M_d(X)$ and $\UM_d(X)$ for $d=1$: a triod, the Hawaiian earring, and the Gehman dendrite. For 
            each continuum $X$, the points in $\M_d(X)$ are marked in green, the points in $\UM_d(X) \setminus \M_d(X)$ are marked in orange and points in $X \setminus \UM_d(X)$ are marked in red.}
            \label{fig:Md_examples_d1}
        \end{figure}

\begin{figure}[ht]
            \centering
            \includegraphics[scale=0.3]{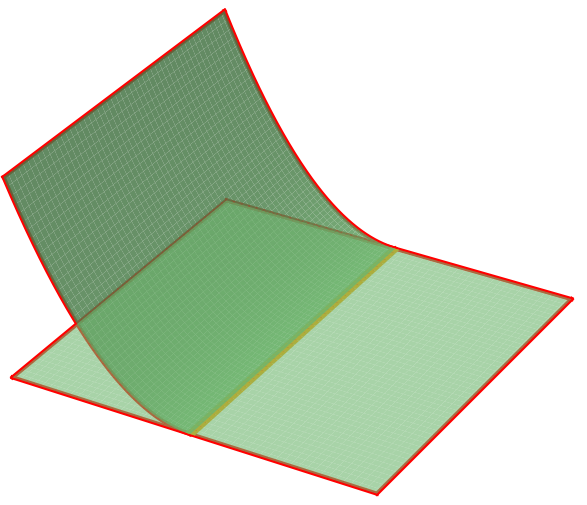}
            \includegraphics[scale=0.3]{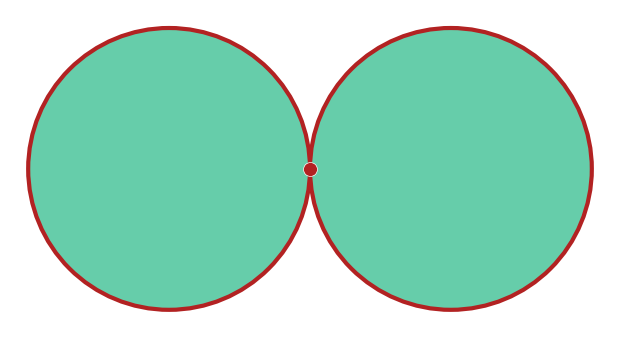}
            \caption{Examples of the sets $\M_d(X)$ and $\UM_d(X)$ for $d=2$: a branched surface and the wedge of two disks. Colours are as in Figure~\ref{fig:Md_examples_d1}.}
            \label{fig:Md_examples_d2}
        \end{figure}

 \begin{exmp} The following examples describe $\M_d(X)$ and $\UM_d(X)$ for some familiar spaces:
\begin{itemize}
    \item  Let $X$ be a $d$-dimensional topological manifold. If $X$ is a manifold without boundary, then $\M_d(X)=X$. If $X$ has a  boundary, then $\M_d(X)=\UM_d(X)$  and $X\setminus \UM_d(X) $ equals the boundary of $X$.
   \item If $G$ is a finite graph, then $G\setminus\UM_1(G)$ consists of the endpoints of $G$ and $\UM_1(G)\setminus\M_1(G)$ consists of the branch points of $G$.
    \item In the Ważewski universal dendrite $D_\omega$, the branch points are dense, so  no point has a neighbourhood homeomorphic to  $(0,1)$. For $d\geq2$, a neighbourhood homeomorphic to $(0,1)^d$ would contain a simple closed curve, which no dendrite contains. Hence  $\M_d(D_\omega)=\emptyset$ for every $d\geq1$. In general, no dendrite with a dense set of branch points is an almost manifold.
\end{itemize}
\end{exmp}

\begin{rem}\label{remark:open_Md}
    Clearly $\M_d(X)$ is open, $\M_d(X)\subset\UM_d(X)$, and $\M_d(X)\cap \M_{d'}(X)=\emptyset$ whenever $d\ne d'\in\N$ by Corollary \ref{cor:invarianceofdomain}.

    Observe that $\UM_d(X)$ is also open. Indeed, let $\mathcal{C}$ be as in Definition~\ref{defn:M_UM} for $x\in\UM_d(X)$ and put $O:=\inter_X\bigcup\mathcal{C}\setminus\bigcup\cubebd(\mathcal{C})$, an open neighbourhood of $x$. For $y\in O$ let $\mathcal{C}_y:=\{C\in\mathcal{C}:y\in C\}$. Then $y\in\cubeinter(C)$ for every $C\in\mathcal{C}_y$, the restrictions of the maps $e_C$ to $\bigcup\mathcal{C}_y$ are as required in Definition~\ref{defn:M_UM}, and $O\setminus\bigcup(\mathcal{C}\setminus\mathcal{C}_y)$ is an open neighbourhood of $y$ contained in $\bigcup\cubeinter(\mathcal{C}_y)$, because each of its points lies in some $C\in\mathcal{C}$, necessarily $C\in\mathcal{C}_y$, and not in $\cubebd(C)$. Hence $O\subset\UM_d(X)$.

    The same argument shows that the cells may be shrunk: if for every $C\in\mathcal{C}$ we choose a $d$-cell $C'\subset\cubeinter(C)$ with $x\in\cubeinter(C')$, then the sets $C\setminus\cubeinter(C')$ are closed by Theorem~\ref{thm:invarianceofdomain}, so $O\setminus\bigcup_{C\in\mathcal{C}}(C\setminus\cubeinter(C'))$ is an open neighbourhood of $x$ contained in $\bigcup_{C\in\mathcal{C}}\cubeinter(C')$. Hence $\{C':C\in\mathcal{C}\}$ is again as in Definition~\ref{defn:M_UM}.
\end{rem}

 \begin{lem}\label{lem:um1-local}
Let $X$ be a metric space and $x\in X$. Then $x\in\UM_1(X)$ if and only if $x$ has a neighbourhood which is a $k$-star with vertex $x$ for some $k\geq2$. In that case $k=\ord (x)$, and $x\in \M_1(X)$ precisely when $k=2$.
\end{lem}

\begin{proof}
Suppose first that a $k$-star $S=A_1\cup\dots\cup A_k$ with vertex $x$ and arms $A_j$ is a neighbourhood of $x$, where $k\geq2$. Put $\mathcal{C}:=\{A_1\cup A_i \mid 2\leq i\leq k\}$, so that $\bigcup\mathcal{C}=S$ and $\bigcup\cubeinter(\mathcal{C})$ is $S$ without the endpoints of the arms other than $x$, again a neighbourhood of $x$. Given $i$, realize $S$ in $\R^2$ as $k$ segments emanating from the origin, with $A_1$ and $A_i$ opposite and the remaining arms in pairwise distinct directions, no two of them opposite. This embeds $\bigcup\mathcal{C}$ into the $k-1$ lines they span and carries $A_1\cup A_i$ into one of them. Hence $x\in\UM_1(X)$.

Conversely, let $\bigcup\cubeinter(\mathcal{C})$ be a neighbourhood of $x$ as in Definition~\ref{defn:M_UM}, put $N:=\inter_X\bigcup\cubeinter(\mathcal{C})$ and write $e:=e_C$, $\mathcal{L}:=\mathcal{L}_C$ for some $C\in\mathcal{C}$. Distinct members of $\mathcal{L}$ meet only at the origin $o$, so $\bigcup\mathcal{L}$ is a union of $2|\mathcal{L}|$ rays emanating from $o$ and otherwise pairwise disjoint. Deleting $o$ from an arc in $\bigcup\mathcal{L}$ leaves at most two connected pieces, each lying in a single ray, so that arc meets every ray in a closed interval. Since $\mathcal{C}$ is finite, $e(\bigcup\mathcal{C})$ meets every ray in a finite union of closed intervals, and hence every point of $e(\bigcup\mathcal{C})$ has arbitrarily small neighbourhoods which are stars with that point as vertex, or singletons. Now $N$ is open in $\bigcup\mathcal{C}$, so $e(N)$ is open in $e(\bigcup\mathcal{C})$ and contains such a neighbourhood $S'$ of $e(x)$, and $S:=e^{-1}(S')$ is a neighbourhood of $x$ in $X$. Moreover $x\in\mathcal{I}(C')$ for some $C'\in\mathcal{C}$, so $S'$ contains an arc with $e(x)$ in its interior and therefore has at least two arms.

Since $S$ is a neighbourhood of $x$, we get $k=\ord (x)$. If $k=2$ then $\mathcal{I}(S)$ is a neighbourhood of $x$ homeomorphic to $(0,1)$. Conversely, a closed subarc of a neighbourhood homeomorphic to $(0,1)$, containing $x$ in its interior, is a $2$-star with vertex $x$.
\end{proof}

\begin{proof}[Proof of Lemma~\ref{keyproperty}]
	Recall that $f$ is an embedding. Choose a compact set $P\subset C$ such that
		$$ f^{-1}(K) \subset\inter_C P \subset P\subset\mathcal{I}(C) \cap{ f^{-1} (\inter_X B)}.$$
	Denote $K':=e(K)\subset \bigcup\mathcal{L}$. We verify the hypotheses of Lemma~\ref{lem:linearalgebra} for the embedding $h:=e\circ f|_{P}:P\to L$ and the compact set $K'$.  We already know that $P$ and $K'$ are compact, all spaces in $\mathcal{L}$ are $d$-dimensional, and $h$ is an embedding with values in $L$. Hence it remains to verify that $L\not\subset\bigcup(\mathcal{L}\setminus\{L\})$ and that $K'\subset\inter_{L}h(P)$.

	For the latter, put $A=f^{-1}(K)$. By the choice of $P$, we have $A\subset\inter_{C}P$, and therefore
	$$ K'=e(K)=h(A) \subset h(\inter_{C}P)\subset h(P). $$
	Since $\inter_{C}P$ is an open subset of $C$ contained in $\mathcal{I}(C)$, Theorem~\ref{thm:invarianceofdomain} implies that $h(\inter_{C}P)$ is open in $L$. Thus $K'\subset\inter_{L}h(P)$, as required.

	For the former, consider arbitrary $L'\in\mathcal{L}\setminus\{L\}$. Then $L,L'\subset\mathbb{L}$ are distinct linear subspaces of the same dimension $d$, and therefore $L\cap L'$ has dimension at most $d-1$.
	In particular, $L\cap L'$ is nowhere dense in $L$. Hence
	$$ L\cap\bigcup(\mathcal{L}\setminus\{L\}) =\bigcup_{L'\in\mathcal{L}\setminus\{L\}}(L\cap L') $$
	is a finite union of nowhere dense subsets of $L$, and therefore is not equal to $L$. This proves that $L\not\subset\bigcup(\mathcal{L}\setminus\{L\})$.

	We can apply Lemma~\ref{lem:linearalgebra}, and so there is $\varepsilon'>0$ such that for every continuous map $u:P\to\bigcup\mathcal{L}$ satisfying $\|e\circ f|_{P}-u\|_{\mathbb{L}}<\varepsilon'$, we have $u(P)\supseteq K'$. Since $e$ is continuous on the compact set $B$, it is uniformly continuous. Therefore there is $\delta>0$ such that $\|e(x)-e(y)\|_{\mathbb{L}}<\varepsilon'$ for every $x,y\in B$ satisfying $\rho(x,y)<\delta$.

	Since $f(P)\supset K$ is a compact subset of $\inter_X B$, choose $\delta'>0$ such that
		$$ B_X(f(P),\delta')\subset\inter_X B.	$$
	Finally, define $\varepsilon:=\min\{\delta,\delta'\}>0$.

	Let $g:C\to X$ be an arbitrary continuous map satisfying $\rho_\infty(f,g)<\varepsilon$. Since $\varepsilon\leq\delta'$, we have
		$$ g(P)\subset B_X(f(P),\delta') \subset\inter_X B$$
		showing, in particular, that $e\circ g|_{P}$ is well-defined. Further, since
		$$ \rho_\infty(f|_{P},g|_{P}) \leq\rho_\infty(f,g)<\varepsilon\leq\delta,$$
	we obtain
		$$ \|(e\circ f|_{P})-(e\circ g|_{P})\|_{\mathbb{L}} <\varepsilon'.$$
		Therefore $(e\circ g)(P)\supseteq K'=e(K)$, and consequently $g(P)\supseteq K$, since $e$ is an embedding.We obtained that $ g(C)\supset g(P)\supset K$, completing the proof.
\end{proof}

\begin{figure}[hb]
    \centering

  \begin{tikzpicture}[x=1.08cm,y=0.8cm,line width=0.8pt]
\definecolor{manifoldgreen}{RGB}{42,139,87}
\definecolor{branchorange}{RGB}{235,163,0}
\definecolor{exceptionred}{RGB}{187,36,40}
\foreach \n in {1,...,32}{
  \pgfmathsetmacro{\leftend}{-4/\n}
  \pgfmathsetmacro{\rightend}{-4/(\n+1)}
  \pgfmathsetmacro{\cx}{(\leftend+\rightend)/2}
  \pgfmathsetmacro{\rr}{(\rightend-\leftend)/2}
  \draw[manifoldgreen] (\cx,0) circle[radius=\rr];
}
\draw[manifoldgreen,densely dotted] (-0.122,0)--(0,0);
\draw[manifoldgreen] (0,0)--(2,0.85) (0,0)--(2,-0.85);
\foreach \n in {2,...,32}{
  \pgfmathsetmacro{\px}{-4/\n}
  \pgfmathsetmacro{\pr}{min(1.5,5/\n)}
  \fill[branchorange] (\px,0) circle[radius=\pr pt];
}
\fill[manifoldgreen] (-4,0) circle[radius=1.5pt];
\fill[exceptionred] (0,0) circle[radius=1.5pt];
\fill[exceptionred] (2,0.85) circle[radius=1.5pt];
\fill[exceptionred] (2,-0.85) circle[radius=1.5pt];
\end{tikzpicture}
     \caption{ The continuum $X$ from Example~\ref{exmp:circle_chain}. The leftmost point has order two. The branch points accumulate at the red point where the two free arms meet.}
    \label{fig:circle_chain}
\end{figure}
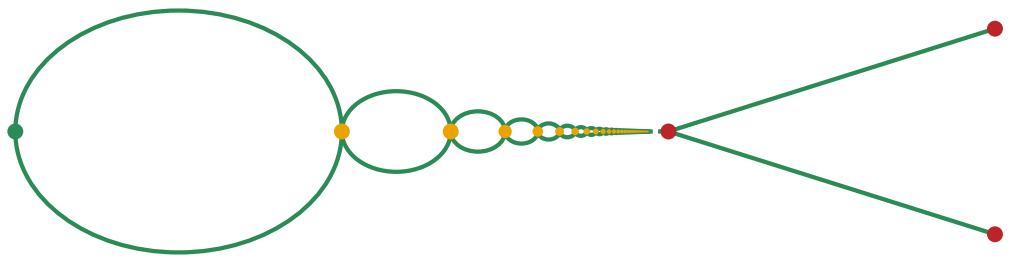

The following example shows how the assumptions of Lemma~\ref{keyproperty} can fail. The space is obtained by gluing two arcs along a convergent sequence of points and its limit, and near the limit point it does not split into independent linear pieces.
\begin{exmp}
\label{exmp:circle_chain}
Let $X=([-1,1] \times \{0,1\})/ \sim$, where $(x_1,x_2) \sim (y_1,y_2)$ iff $(x_1,x_2) =(y_1,y_2)$ or $x_1=y_1 \in\{-\frac{1}n, n \in \N\} \cup \{0\}$ (see Figure~\ref{fig:circle_chain}). Then

\begin{enumerate}
    \item  $\M_1(X)=\{[(x_1,x_2)]_\sim :x_1 \notin \{1,0\}\cup\{-\frac{1}n:n\geq2\}\}$,
    \item $\UM_1(X) \setminus \M_1(X)=\{[(x_1,x_2)]_\sim  :x_1 \in \{-\frac{1}n , n \geq 2\} \}$ (depicted in orange in Figure~\ref{fig:circle_chain}),
    \item  $X\setminus\UM_1(X)=\{[(1,1)]_\sim,[(1,0)]_\sim,[(0,0)]_\sim\}$ (endpoints and the  limit of the sequence  of gluing points, depicted in red in Figure~\ref{fig:circle_chain}).
\end{enumerate}

\end{exmp}

\begin{defn}
\label{defn:almost_manifold}
    We say that $X$ is an \textit{almost  manifold (of dimension $d\in\N$)} or an almost $d$-manifold if it is a Peano continuum, $\M_d(X)$ is dense in $X$ and for every $\varepsilon>0$ there exists a continuous function $f_\varepsilon: X\to X$ such that $\rho_\infty(f_\varepsilon,\id_X)<\varepsilon$ and $f_{\varepsilon}(X) \subset \UM_d(X)$.
\end{defn}

\begin{rem}
The density of $\M_d(X)$ means that $X$ is almost $d$-Euclidean in the terminology of Amir and Hoyrup~\cite{AmirHoyrup2024}, and the approximation condition says  that $X\setminus\UM_d(X)$ is a $Z$-set in the sense of \cite[Definition~2]{Dijkstra1990}: for every $\varepsilon>0$, there is a continuous self-map of $X$ that is $\varepsilon$-close to $\id_X$ and whose image avoids $X\setminus\UM_d(X)$.
\end{rem}

 By Remark~\ref{remark:open_Md}, the dimension $d$ of an almost manifold is unique, so we often omit it.

\begin{prop}\label{cutpointsinUM}
    Let $X$ be an almost $d$-manifold and $x\in X$ a cut point of $X$. Then $x\in\UM_d(X)$.
\end{prop}
\begin{proof}
    Since $x$ is a cut point, $X\setminus\{x\}$ has at least two connected components. Fix two distinct connected components $X_1,X_2$ of $X\setminus\{x\}$ and choose $y_i\in X_i$. Note that each $X_i$ is open in $X$, being a component of an open subset of a Peano space, thus there is $\eps>0$ such that $B_X(y_i,\eps)\subset X_i$ for $i=1,2$. There is $f_\varepsilon\in\C(X)$ such that $\rho_\infty(f_\varepsilon,\id_X)<\varepsilon$ and $f_{\varepsilon}(X) \subset \UM_d(X)$ since $X$ is an almost $d$-manifold. Further, $f_\eps(X)$ is connected and $f_\eps(y_i)\in B_X(y_i,\eps)\subset X_i$ for $i=1,2$, so $f_\eps(X)$ meets both $X_1$ and $X_2$. As every connected subset of $X\setminus\{x\}$ lies in a single component, this forces $x\in f_\eps(X)\subset\UM_d(X)$.
\end{proof}

\begin{exmp}\label{exmp:wedge_disks}
    The  continuum $W$  obtained by wedging two disks at a boundary point, shown in Figure~\ref{fig:Md_examples_d2}, is not an almost manifold. First note that if it were an almost manifold, it would be an almost $2$-manifold since $\M_2(W)$ is dense in $W$. Consequently, the point $w$ at which the two disks $D_1,D_2$ are wedged, which is the unique cut point of $W$, would have to lie in $\UM_2(W)$ by Proposition \ref{cutpointsinUM} and hence in $\cubeinter(C)$ for some $2$-cell $C\subset W$. However, an open $2$-dimensional disk contains no cut points and thus $\cubeinter(C)\setminus\{w\}$ would necessarily be connected, so it would lie in a single component of $W\setminus\{w\}$ and consequently in $ D_i$ for some $i\in\{1,2\}$.

    Further, by compactness we would obtain $C\subset\cl{\cubeinter(C)}\subset D_i$ and therefore by Theorem \ref{thm:invarianceofdomain}
    also $\cubeinter(C)\subset\cubeinter(D_i)$ as $C$ and $D_i$ are of the same dimension. This contradicts $w\in\cubebd(D_i)$.
\end{exmp}

\begin{prop}\label{almostmanifold->LC}
    Let $X$, $Y$ be Peano continua. If $\bigcup_{d\in\N}\M_d(X)$ is dense in $X$ (in particular, if $X$ is an almost manifold), then for every $f\in\C(X,Y)$, $\varepsilon>0$ and $N\subset X$ nowhere dense there exists $g\in\LC(X,Y)$ such that $\rho_\infty(f,g)<\varepsilon$, $f(X)= g(X)$ and $g|_N=f|_N$.
\end{prop}

\begin{proof}
	If $Y$ is a singleton, it is enough to take $g=f$, hence assume that $Y$ is nondegenerate.Every $x\in \M_d(X)$ has a neighbourhood homeomorphic to $(0,1)^d$ and hence also a compact neighbourhood in $X$ which is a $d$-cell.

	Let $f\in\C(X,Y)$, $\varepsilon>0$ and let $N\subset X$ be nowhere dense. Replacing $N$ by $\overline N$ if necessary, we may assume that $N$ is closed. Choose $\delta>0$ such that $\rho_X(x,y)<\delta$ implies $\rho_Y(f(x),f(y))<\varepsilon$. Since $\bigcup_{d\in\N} \M_d(X)$ is dense in $X$ and $N$ is nowhere dense, there exists a sequence of pairwise disjoint regularly closed $d_i$-cells $D_i\subset X\setminus N$ with $\diam D_i<\min\{\delta,2^{-i}\}$ and such that $\overline{\cup_i D_i}=X$. Let $\mathcal D=\{D_i : i\in \N\}\cup \{\{x\}: x\not\in \cup_i D_i\}$. With a proper choice of $D_i$, the set $\mathcal D$ is a null decomposition of $X$ whose nonsingleton elements are starlike-equivalent in the terminology of \cite{MeierOrsonRay2023}. Denote by $Q$ the quotient space $Q=X/\mathcal D$ and let $q\colon X\to Q$ be the quotient map. Note that $Q$ is a compact metrizable space, and let $\rho_Q$ be a compatible metric on $Q$. All nonsingleton fibres of $q$ are contained in the open set $U=X\setminus N$. Then, by \cite[Theorem~3.3]{MeierOrsonRay2023}, there exists a sequence of homeomorphisms $h_n\colon X\to Q$ such that $\lim_{n\to\infty}\rho_\infty(h_n,q)=0$ and $h_n|_N=q|_N$. Since for every $x\in Q$ we have $\diam(q^{-1}(x))<\delta$, there is $\eta>0$ such that if $\rho_Q(q(x),q(y))<\eta$ then $\rho_X(x,y)<\delta$.Choose $n$ sufficiently large, so that $h:=h_n$ satisfies $\rho_\infty(h,q)<\eta$ and put $r=h^{-1}\circ q$. Then for every $x\in X$
		$$ \rho_Q(q(r(x)),q(x))=\rho_Q(q(r(x)),h(r(x)))<\eta,$$
	and so $\rho_X(r(x),x)<\delta$. We obtain that $g=f\circ r$ satisfies $\rho_\infty(f,g)<\varepsilon$. Moreover, $r$ is onto, $r|_N=\id_N$, and is constant on each $D_i$, thus $g(X)=f(X)$, $g|_N=f|_N$, and $g\in\LC(X,Y)$, completing the proof.
	\end{proof}
We will need the following property of manifolds with boundary (see \cite[Proposition 3.42]{hatcher}).
\begin{lem}
\label{lem:collars}
    If $X$ is a compact manifold with boundary, then $\partial X$ has a collar, that is, there is a neighbourhood $U$ of $\partial X$ homeomorphic to $\partial X \times [0,1)$.
\end{lem}

\begin{prop}\label{prop:manifolds_are_am}
  Compact connected manifolds of dimension $d\geq 1$, with or without boundary, are almost manifolds.
\end{prop}

\begin{proof}
Both are Peano continua. Let $d$ be the dimension of $X$. Consider two cases:
\begin{enumerate}
\item \textit{$X$ is a manifold without boundary:} $\M_d(X) = \UM_d(X) = X$, so $f_\eps= \id_X$ works.
\item \textit{$X$ is a manifold with boundary:} Interior points lie in $\M_d(X)$.  A boundary point $x\in\partial X$ cannot lie in $\UM_d(X)$. Otherwise $x\in\cubeinter(C)$ for some  embedded  $d$-cell $C$. Restrict a parametrization of $\cubeinter(C)$ to a small open neighbourhood of the preimage of  $x$  whose image lies in a boundary chart of $X$. Composition with that chart embeds an open subset of $\R^d$ into $\R^d$, with image contained in a closed halfspace and containing a point of its boundary hyperplane. Invariance of domain makes this image open in $\R^d$, which is impossible.  Hence $\partial X \cap \UM_d(X) =
\emptyset$, giving $\UM_d(X) = \M_d(X) = X\setminus\partial X$, dense since $\partial X$ is a $(d{-}1)$-dimensional submanifold.

For the approximation, the collar theorem provides an embedding $c\colon \partial X\times[0,1) \to  X$ with $c(x,0)=x$ and $c(\partial X\times(0,1))\subset X\setminus\partial X$.  Given $\eps>0$, choose $\delta\in(0,\eps)$ so that $c(x,t)$ is within $\eps/2$ of $x$ for all $t\leq\delta$.  Define
$$  f_\eps(p)=
  \begin{cases}
    c\!\left(x,\max(t,\delta)\right) & p=c(x,t),\quad
      x\in\partial X,\; t\in[0,\delta],\\
    p & \text{otherwise.}
  \end{cases}
$$
Then $f_\eps$ is continuous, $\rho_\infty(f_\varepsilon,\id_X)<\eps$, and $f_\eps(X)\subset X\setminus\partial X = \UM_d(X)$.
\end{enumerate}
\end{proof}

\begin{prop}

\label{prop:graphs_are_am}
  Every finite topological graph is an almost $1$-manifold.
\end{prop}
\begin{proof}
Let $G$ be a finite graph with vertex set $V$. Then $G$ is a Peano continuum in which every point has a star neighbourhood with that point as vertex, the number of arms being the degree of the point. By Lemma~\ref{lem:um1-local}, $\M_1(G)$ consists of the points of degree two, $\UM_1(G)\setminus \M_1(G)$ of the vertices of degree at least three, and $G\setminus\UM_1(G)$ of the vertices of degree one. In particular $\M_1(G)\supseteq G\setminus V$ is dense.

Let $E_1\subset V$ be the degree-$1$ vertices. Parametrize the unique
incident edge of each $v\in E_1$ as $[0,1]$ with $v=0$, choosing $\delta>0$ so small that the intervals $[0,\delta]$ are pairwise disjoint, avoid all other vertices and have diameter less than $\eps$. Define $f_\eps$ by $f_\eps(t) = \max(t,\delta)$ on each such edge-interval and $f_\eps=\id_G$ elsewhere.  Then $f_\eps$ is continuous, $\rho_\infty(f_\eps,\id_G)<\eps$, and $f_\eps(G)\subset\UM_1(G)$.
\end{proof}

 \begin{prop}
\label{prop:hawaiian_not_am}
    The Hawaiian earring $H$ (see Figure~\ref{fig:Md_examples_d1}) is not an almost $1$-manifold even though $\M_1(H)$ is dense in $H$.
\end{prop}
\begin{proof}
    Let $v$ be the unique branch point of $H$. The point $v$ is a cut point of infinite order, so $v\notin\UM_1(H)$ by Lemma~\ref{lem:um1-local}. Hence $H$ is not an almost $1$-manifold by Proposition~\ref{cutpointsinUM}. We have that $\M_1(H)=\UM_1(H)= H \setminus\{v\}$ is dense in $H$.
\end{proof}

 \begin{exmp}\label{ex:W-Fomega}
The two dendrites below both have a dense set of manifold points, but neither of them is an almost $1$-manifold. They fail for different reasons, and by Theorem~\ref{thm:dendrite-equivalences} these are the only possible reasons.

Let
$$
W:=\left([-1,1]\times\{0\}\right)\ \cup \bigcup_{n\geq2}\left(\left\{\tfrac1n\right\}\times\left[0,\tfrac1n\right]\right),
$$
that is, the arc $[-1,1]\times\{0\}$ with a spike of height $\tfrac1n$ attached at the point $(\tfrac1n,0)$ for every $n\geq2$, and let $F_\omega$, the $\omega$-star, be the union of countably many arcs which have one common endpoint $v$, are otherwise pairwise disjoint, and have diameters tending to zero. Then
$$
\Br(W)=\left\{\left(\tfrac1n,0\right):n\geq2\right\},\qquad
\End(W)=\{(-1,0),(1,0)\}\cup\left\{\left(\tfrac1n,\tfrac1n\right):n\geq2\right\},
$$
$$
\M_1(W)=W\setminus\left(\Br(W)\cup\End(W)\cup\{(0,0)\}\right),
$$
while $\Br(F_\omega)=\{v\}$, the set $\End(F_\omega)$ consists of the free endpoints of the arcs, and $\M_1(F_\omega)=F_\omega\setminus(\End(F_\omega)\cup\{v\})$. In particular $\M_1(W)$ and $\M_1(F_\omega)$ are dense in $W$ and $F_\omega$, respectively.

By Lemma~\ref{lem:um1-local} we have $(0,0)\notin\UM_1(W)$ and $v\notin\UM_1(F_\omega)$: the order of $v$ is infinite, while every neighbourhood of $(0,0)$ contains branch points of $W$ other than $(0,0)$, so none of them is a star with vertex $(0,0)$.
\end{exmp}

\begin{figure}[ht]
    \centering
    \includegraphics[width=0.8\linewidth]{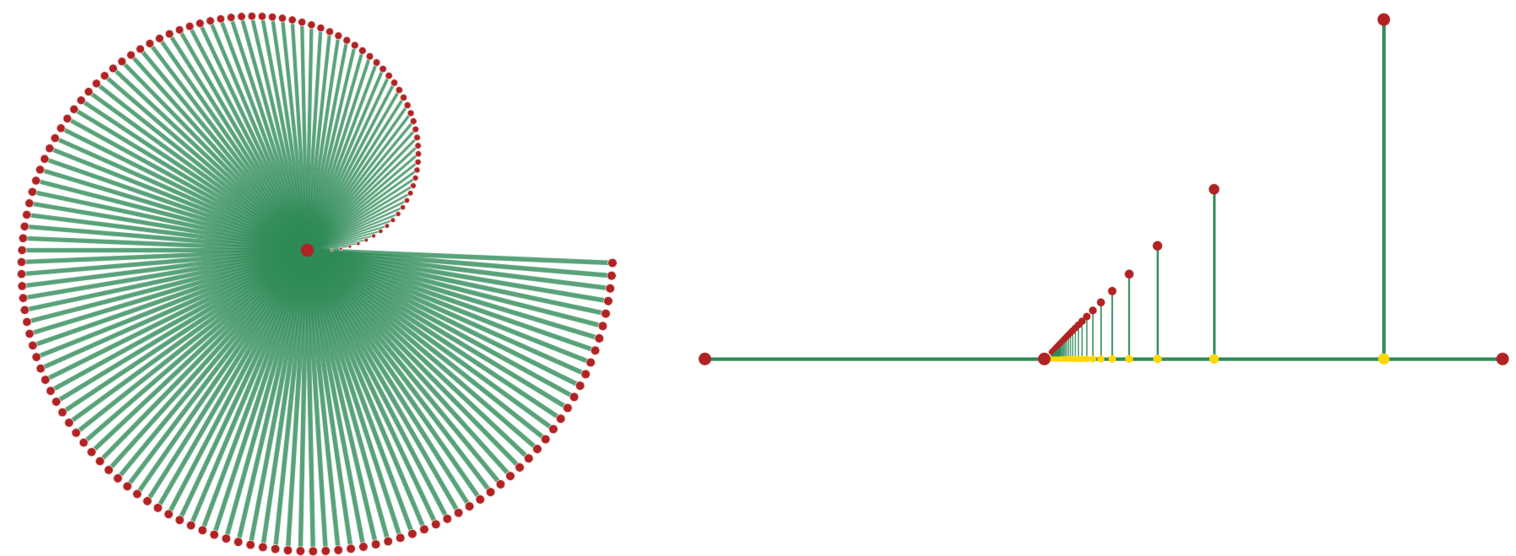}

    \caption{The dendrites $F_\omega$  and $W$ of Example~\ref{ex:W-Fomega}, with the colours of Figure~\ref{fig:Md_examples_d1}. In $W$ the branch points accumulate at the point $(0,0)$ of order two and in $F_\omega$ there is a single branch point, of infinite order.}
    \label{fig:W_Fomega}
\end{figure}

 \begin{thm}\label{thm:dendrite-equivalences}
    For a nondegenerate dendrite $D$ the following conditions are equivalent:
    \begin{enumerate}
        \item\label{thm:dendrite-equivalences:1} $D$ is an almost $1$-manifold,
        \item\label{thm:dendrite-equivalences:2} $\UM_1(D)=D\setminus\End(D)$,
        \item\label{thm:dendrite-equivalences:3} $\UM_1(D)\supset D\setminus\End(D)$,
        \item\label{thm:dendrite-equivalences:4} $\End(D)$ is closed,
        \item\label{thm:dendrite-equivalences:5} $D$ contains no copy of $F_\omega$ or $W$ (see Example~\ref{ex:W-Fomega} and Figure~\ref{fig:W_Fomega}).
    \end{enumerate}
\end{thm}
\begin{proof}
\mbox{$\eqref{thm:dendrite-equivalences:1}\Rightarrow\eqref{thm:dendrite-equivalences:3}$}: follows from Proposition \ref{cutpointsinUM} as non-cut points are endpoints in dendrites.

\mbox{$\eqref{thm:dendrite-equivalences:3}\Rightarrow\eqref{thm:dendrite-equivalences:2}$}: by Lemma \ref{lem:um1-local} we have $\UM_1(D)\cap\End(D)=\emptyset$.

\mbox{$\eqref{thm:dendrite-equivalences:2}\Rightarrow\eqref{thm:dendrite-equivalences:1}$}: Every nonempty open subset of $D$ contains a nondegenerate arc and hence a point of order at least two, so $D\setminus\End(D)$ is dense in $D$. Let $x\in D\setminus\End(D)=\UM_1(D)$ and let $S$ be a $k$-star neighbourhood of $x$ with vertex $x$ given by Lemma~\ref{lem:um1-local}. Every neighbourhood of $x$ contains points of $\inter_D S$ lying in the interior of an arm of $S$, and such points have order $2$ and hence belong to $\M_1(D)$ by Lemma~\ref{lem:um1-local}. Therefore $\M_1(D)$ is dense in $D$.

Fix $\eps>0$ and let $T$ be the convex hull of a finite $\eps$-dense set $P\subset \M_1(D)$. Then $T$ is a finite tree whose points lie on arcs joining points of $P$ and so have order at least $2$, so $T\subset\UM_1(D)$. Let $r\colon D\to T$ be the first point retraction and let $y\in D$. Choosing $p\in P$ with $\rho(y,p)<\eps$ and using that $r(y)$ lies on the arc joining $y$ to $p$, we obtain $\rho(y,r(y))\leq\rho(y,p)<\eps$  by convexity of the fixed metric. Thus $\rho_\infty(r,\id_D)<\eps$ and $D$ is an almost $1$-manifold.

\mbox{$\eqref{thm:dendrite-equivalences:2}\Rightarrow\eqref{thm:dendrite-equivalences:4}$}: $\UM_1(D)$ is always open by Remark \ref{remark:open_Md}.

\mbox{$\eqref{thm:dendrite-equivalences:4}\Leftrightarrow\eqref{thm:dendrite-equivalences:5}$}: follows from {\cite[Theorem 3.3]{ACPS}}.

\mbox{$\eqref{thm:dendrite-equivalences:4}\Rightarrow\eqref{thm:dendrite-equivalences:3}$}: Let $x\in D\setminus\End(D)$.
By \cite[Theorem~3.1]{AcostaHernandezMartinez2009}, $x$ has a finite-tree neighbourhood. Shrinking it to a smaller neighbourhood of $x$ gives a $k$-star, where $k=\ord (x)\geq2$. We obtain that $x\in\UM_1(D)$ by Lemma~\ref{lem:um1-local}, completing the proof.
\end{proof}
\begin{exmp}
\label{exmp:gehman_and_universal}
Theorem \ref{thm:dendrite-equivalences} implies that the Gehman dendrite (see Figure~\ref{fig:Md_examples_d1}) is an almost $1$-manifold: its set of endpoints is homeomorphic to the Cantor set, hence compact. By contrast, the Ważewski universal dendrite $D_\omega$ is not an almost $1$-manifold by the same theorem: it contains a copy of every dendrite, in particular, a copy of $F_\omega$.
\end{exmp}

\begin{prop}\label{prop:product-almost-manifolds}
Let $X_1,\ldots,X_n$ be almost manifolds of dimensions $d_1,\ldots,d_n$, respectively. Then
$$  X_1\times\cdots\times X_n$$
is an almost manifold of dimension $d_1+\cdots+d_n$.
\end{prop}

\begin{proof}
Put $d=d_1+\cdots+d_n$ and $X=X_1\times\cdots\times X_n$. Since finite products of compact connected locally connected metrizable spaces are again compact, connected, locally connected and metrizable, $X$ is a Peano continuum.

First, observe that
$$\M_{d_1}(X_1)\times\cdots\times \M_{d_n}(X_n)\subset \M_d(X),$$
because if  $x_i\in \M_{d_i}(X_i)$ for every $i$, then each $x_i$ has a neighbourhood homeomorphic to $(0,1)^{d_i}$, and the product of these neighbourhoods is homeomorphic to $(0,1)^d$. Since each $\M_{d_i}(X_i)$ is dense in $X_i$, their product is dense in $X$. Hence $\M_d(X)$ is dense in $X$.

We next show that
$$\UM_{d_1}(X_1)\times\cdots\times\UM_{d_n}(X_n)\subset \UM_d(X).$$
Let $x=(x_1,\ldots,x_n)$ with $x_i\in\UM_{d_i}(X_i)$ for every $i$. For each$i$, choose a neighbourhood of $x_i$ as in the definition of$\UM_{d_i}(X_i)$, covered by cell-interiors of finitely many $d_i$-cells. Taking products of these cells gives finitely many $d$-cells whose cell-interiors cover a neighbourhood of $x$.

It remains only to check the linear condition. Fix one product cell
$$C=C_1\times\cdots\times C_n.$$
For each $i$, let $e_i$ be the embedding and let $L_i$ be the distinguished linear subspace corresponding to $C_i$ in the definition of $\UM_{d_i}(X_i)$. Define
$$ e=e_1\times\cdots\times e_n.$$
This is an embedding into a finite union of linear subspaces of the product of the corresponding normed spaces. Each of these subspaces has dimension $d$, as required. The distinguished subspace for $C$ is
$$L_1\times\cdots\times L_n.$$

 Moreover,
$$e(C) = e_1(C_1)\times\cdots\times e_n(C_n)\subset L_1\times\cdots\times L_n.$$
Thus $x\in\UM_d(X)$.

Finally, let $\varepsilon>0$. Since each $X_i$ is an almost manifold, there is
a map $f_i\colon X_i\to X_i$ such that
$$ \rho_\infty(f_i,\id_{X_i})<\varepsilon \quad\text{and}\quad f_i(X_i)\subset \UM_{d_i}(X_i).$$
Define
$$f=f_1\times\cdots\times f_n\colon X\to X.$$
Then $\rho_\infty(f,\id_X)<\varepsilon$ in the max product metric, and by the
inclusion proved above,
$$ f(X)\subset \UM_{d_1}(X_1)\times\cdots\times\UM_{d_n}(X_n)\subset \UM_d(X).$$
Therefore $X$ is an almost manifold of dimension $d$.
\end{proof}

 \begin{rem}
 \label{cor:branched_surface}
  Proposition~\ref{prop:product-almost-manifolds} gives us a  tool to construct higher-dimensional almost manifolds. In particular, the branched surface in Figure~\ref{fig:Md_examples_d2} is an almost 2-manifold, as it is homeomorphic to a product of the triod and the arc, which are almost 1-manifolds by Proposition~\ref{prop:graphs_are_am}.
\end{rem}

\section{Proof of Theorem~\ref{thm:A}}\label{sec:proof}

Theorem~\ref{thm:A} follows from Lemma~\ref{intG_naredense} by a Baire category argument. The proof of Lemma~\ref{intG_naredense} uses Proposition~\ref{almostmanifold->LC} for approximation by maps in $\LC(X)$ and Lemma~\ref{keyproperty} to obtain coverings preserved under sufficiently small perturbations.

 \begin{lem}\label{intG_naredense}
Let $X$ be an almost $d$-manifold. Let $s>0$ be such that $\underline{\dim}_{\mathrm B}U>s$ for every nonempty open $U\subset X$. For $n,j\in\N$, put
$$
\begin{aligned}
G_n=\{v\in\C(X):\ \forall x\in X,\quad
&B_X(x,1/n)\subset\UM_d(X)\ \Longrightarrow\\
&\quad \exists {\ell}\in\N:\ v^{{\ell}}(B_X(x,1/n))=X\}
\end{aligned}
$$
and
$$ V_{s,j}:=\{v\in\C(X):\ \exists\,0<\eta<1/(j+1),\quad h(v,\eta)\geq s|\log\eta|\}. $$
Then $\inter_{\CT(X)}(G_n{\cap V_{s,j}}\cap\CT(X))$ is dense in $\CT(X)$.
\end{lem}

\begin{proof}
Fix $f\in\CT(X)$,  $n,j\in\N$, $s$ as above and $\varepsilon>0$.
We will construct
$g\in\C(X)$ and $\xi>0$ such that
  \begin{equation}\label{maincond:Gn-open}
\emptyset\ne B_{\C(X)}(g,\xi)\cap\CT(X) \subset B_{\C(X)}(f,\varepsilon)\cap G_n{\cap V_{s,j}}\cap\CT(X).
\end{equation}

By  Proposition~\ref{almostmanifold->LC} choose $f''\in\LC(X)$ with $\rho_\infty(f,f'')<\varepsilon/8$. The definition of  an almost manifold supplies $r\in\C(X)$ with $\rho_\infty(r,\id_X)<\varepsilon/8$ and $r(X)\subset\UM_d(X)$. Set $f':=r\circ f''$. Then
$$ f'\in\LC(X),\qquad f'(X)\subset\UM_d(X),\qquad \rho_\infty(f,f')<\varepsilon/4. $$
Choose $0<\delta<\min\{1/n,\varepsilon/12\}$ so that for each $E\subset X$ we have
\begin{equation}\label{eq:f-oscillation}
\diam E<\delta\quad\Longrightarrow\quad \diam f(E)<\varepsilon/12.
\end{equation}
Put $N:=X\setminus\UM_d(X)$, which is a closed and nowhere dense set. If $N\ne\emptyset$ then $N$ and $f'(N)$ are disjoint compact sets, and so we can decrease $\delta$ so that
\begin{equation}\label{eq:exceptional-separation}
\rho\bigl(B_X(N,\delta),f'(B_X(N,\delta))\bigr)>\delta.
\end{equation}
If $N=\emptyset$, put $M:=X$ and otherwise choose a finite $\delta/2$-dense set $Q\subset \M_d(X)$ and put
$$M:=Q\cup\bigl(X\setminus B_X(N,\delta/2)\bigr).$$
In both cases $M$ is compact and satisfies (here $B_X(\emptyset,\delta)=\emptyset$):
\begin{equation}\label{eq:M-properties}
X\setminus B_X(N,\delta)\subset M\subset\UM_d(X),\qquad B_X(M,\delta)=X.
\end{equation}

For each $x\in M$, choose a finite set $\mathcal{C}_x$ as in Definition~\ref{defn:M_UM}. Shrinking the cells around $x$ as in Remark~\ref{remark:open_Md}, we may assume $\diam\bigcup\mathcal{C}_x\leq\varepsilon/4$. Let
$$ O_x:=\inter_X\bigcup\mathcal{C}_x\setminus\bigcup\cubebd(\mathcal{C}_x) $$
and note that $O_x$ is an open neighbourhood of  $x$ in $X$. Let $\mathcal U$ be a finite cover of $M$ consisting of these sets and let $\lambda>0$  be a Lebesgue number of  the open cover
$\mathcal U\cup\{X\setminus M\}$  of $X$. By Proposition~\ref{cor:cover_disjoint_int} choose a finite cover $\H$ of $X$ consisting of Peano continua with nonempty pairwise disjoint interiors such that $\mesh\H<\min\{\lambda,\delta\}$.Put
\begin{equation}\label{def:setA}
\H^M:=\{H\in\H:H\cap M\ne\emptyset\},\qquad A:=\bigcup\H^M.
\end{equation}
Fix $H\in\H^M$ and find $O_x\in\mathcal U$ containing $H$, which is possible because $H$ meets $M$. We then define $\mathcal{C}_H:=\mathcal{C}_x$ and $B_H:=\bigcup\mathcal{C}_H$, so we immediately obtain
\begin{equation}\label{eq:target-interior}
H\subset\inter_X B_H\setminus \bigcup\cubebd(\mathcal{C}_H),\qquad \diam B_H\leq\varepsilon/4.
\end{equation}

Fix an arbitrary $C\in\mathcal{C}_H$. Note that $H\cap C$ is compact and $H\cap C\subset\mathcal{I}(C)$, since $H\cap\cubebd(C)\subset H\cap \bigcup\cubebd(\mathcal{C}_H)=\emptyset$ by \eqref{eq:target-interior}. By \eqref{eq:target-interior}, $B_H$ is a compact neighbourhood of $H$, and hence of $H\cap C$. The normed space $(\mathbb{L},\|\cdot\|)$, the family $\mathcal{L}$, the subspace $L\in\mathcal{L}$ and the embedding $e:B_H\to\bigcup\mathcal{L}$ with $e(C)\subset L$ required in Lemma~\ref{keyproperty} come from the choice $B_H=\bigcup\mathcal{C}_H$. Thus Lemma~\ref{keyproperty} applies to the inclusion $p_{C;H}:C\to X$ with $K:=H\cap C$. Therefore there exists $\eta_{C;H}>0$ such that every $\eta_{C;H}$-close perturbation of $p_{C;H}$ covers $H\cap C$.

Having made these choices for every $H\in\H^M$, let
\begin{equation}\label{eq:xi-before-cells}
\xi:=\min\bigl\{\delta,\min_{C\in\mathcal{C}_H,\,H\in\H^M}\eta_{C;H}\bigr\}>0.
\end{equation}

\begin{claim}\label{clm:C}
There  is  $n_0\in\N$ such that, for every $q\geq n_0$ and $x,y\in X$, there is  an $\varepsilon/4$-chain  $(x_0,\ldots,x_q)$ from $x$ to $y$ whose intermediate points lie in $M$.
\end{claim}

\begin{proofofclaim}
	Since $f$ is chain transitive and $X$ is a continuum, $f$ is chain mixing by \cite[Corollary~14]{chain_mixing}. Hence there is $n_0\in\N$ such that for every $q\geq n_0$ and $x,y\in X$ there is a $\delta$ chain $(y_0,\ldots,y_q)$ of $f$ from $x$ to $y$. Put $x_0=x$, $x_q=y$, and by \eqref{eq:M-properties} choose $x_i\in M$ with $\rho(x_i,y_i)<\delta$ for $0<i<q$. By \eqref{eq:f-oscillation},
	$$ \rho(f(x_i),x_{i+1})\leq\rho(f(x_i),f(y_i))+\rho(f(y_i),y_{i+1})+\rho(y_{i+1},x_{i+1})<\varepsilon/12+\delta+\delta<\varepsilon/4,$$
	so $(x_0,\ldots,x_q)$ is the required chain.
\end{proofofclaim}

Fix $x_0\in M$ and use Claim~\ref{clm:C} to choose an $\varepsilon/4$-chain $x_0,\ldots,x_{n_0}=x_0$ in $M$. For $0\leq i<n_0$, choose $H_i\in\H^M$ containing $x_i$. Since $\rho(f(x_i),x_{i+1})<\varepsilon/4$, there is a neighbourhood $W_i$ of $x_i$ with $f(W_i)\subset B_X(x_{i+1},\varepsilon/4)$. As $H_i=\overline{\inter_X H_i}$ and $\M_d(X)$ is open and dense, the set $W_i\cap\inter_X H_i\cap\M_d(X)$ is nonempty and open, so it contains a $d$-cell $K_i$, and
$$ f(K_i)\subset B_X(x_{i+1},\varepsilon/4).$$
As $K_i$ has nonempty interior, $\underline{\dim}_{\mathrm B}K_i>s$, so for small enough $0<\eta<1/(j+1)$ each $K_i$ contains $m:=\lceil\eta^{-s}\rceil$ points $z_{i,a}$, $1\leq a\leq m$, with $\rho(z_{i,a},z_{i,b})>4\eta$ for $a\neq b$.

For $H\in\H\setminus\H^M$, put $B_H:=H$.  Applying Proposition~\ref{cor:cover_disjoint_int} to each $H\in\H$, we obtain a finite cover $\F$ of $X$ by Peano continua such that $\mesh\F<\min\{\xi/8,\eta\}$, and $\F$ refines $\H$. Its members have nonempty pairwise disjoint interiors in $X$. Indeed, if $F\in\F$ and $F\subset H\in\H$, then $\inter_H F$ is a nonempty open subset of $H=\cl{\inter_X H}$, so $\inter_H F\cap\inter_X H$ is a nonempty open subset of $X$ contained in $F$. Moreover, $\inter_X F\subset\inter_H F\cap\inter_X H$, and distinct members of $\H$ have disjoint interiors. Let $\F^M:=\{F\in\F:F\subset\bigcup\H^M\}$ and note that $\bigcup\F^M=\bigcup\H^M\supset M$ since $\F$ refines $\H$. For each $i,a$, fix $P_{i,a}\in\F$ containing $z_{i,a}$. Since $z_{i,a}\in\inter_X H_i$, family $\H$ satisfies Remark~\ref{rem:cover_disjoint_int} and $\F$ is its refinement, we obtain that $P_{i,a}\subset H_i$, hence $P_{i,a}\in\F^M$. Note also that $\rho(P_{i,a},P_{i,b})>2\eta$ whenever $a\neq b$.
For each $F\in\F^M$, define
$$ \B_F:=\{B_{H}:H\in\H,\ \rho(B_{H},f(F))<\varepsilon/4\},\qquad Y_F:=\bigcup\B_F,$$
$$\mathcal{C}_F:=\bigcup\{\mathcal{C}_{H}:H\in\H^M,\ \rho(B_{H},f(F))<\varepsilon/4\}.$$

Fix $z\in X$. Since  $f$ is chain transitive, it is surjective and so there is $y\in X$ with $f(y)=z$. Choose ${ y_0}\in M$ with $\rho(y,{ y_0})<\delta$. Further, choose $F\in\F^M$ containing ${y_0}$  by $\bigcup\F^M\supset M$ and $H'\in\H$ containing $z$ by $\bigcup\H=X$. By \eqref{eq:f-oscillation} we obtain that 
$$\rho(B_{H'},f(F))\leq\rho(z,f({ y_0}))<\varepsilon/12.$$
Thus $B_{H'}\in\B_F$, and consequently $z\in H'\subset B_{H'}\subset Y_F$. Since $z\in X$ was arbitrary, we obtain
\begin{equation}\label{eq:selected-coverage}
	\bigcup_{F\in\F^M}Y_F=X.
\end{equation}

Fix any $F\in\F^M$. Put $W_F:=B_X(f(F),\varepsilon/4)$. Since $f(F)$ is connected and $\rho$ is convex, $W_F$ is connected. For $z\in W_F$, choose $H'\in\H$ containing $z$; then
$$ \rho(B_{H'},f(F))\leq\rho(z,f(F))<\varepsilon/4,$$
since $H'\subset B_{H'}$. Hence $B_{H'}\in\B_F$ and thus $z\in Y_F$. Therefore $W_F\subset Y_F$. Moreover, every member of $\B_F$ meets $W_F$ by its defining distance condition, so $Y_F$ is connected and therefore is a Peano continuum as a finite union of Peano continua $B_{H'}$. Finally, $\rho_\infty(f,f')<\varepsilon/4$ implies
$$ f'(F)\subset W_F\subset Y_F. $$

The set of points at which $f'$ is locally constant and $\M_d(X)$ are both open and dense in $X$. Thus there is an open nonempty set $V_F\subset\inter_X F\cap \M_d(X)$ such that $|f'(V_F)|=1$. Since $V_F\subset \M_d(X)$, each point in $V_F$ has a neighbourhood that is a $d$-cell. After passing to a subcell of any such cell-neighbourhood if necessary, choose a $d$-cell $Q_F\subset V_F$. Note that $|f'(Q_F)|=1$ and $\cubeinter(Q_F)$ is open in $X$ since it is open in $V_F$ by Theorem~\ref{thm:invarianceofdomain} and $V_F$ is open in $X$.

Choose a family $\D_F$ of $|\mathcal{C}_F|$-many pairwise disjoint $d$-cells such that  $D\subset \cubeinter(Q_F)$ for every $D\in\D_F$ and fix a bijection $c_F:\D_F\to\mathcal{C}_F$. Further, choose  pairwise disjoint sets $E_D\subset\cubeinter(Q_F)$, $D\in\D_F$, such that each $E_D$ is a closed neighbourhood of $D$, i.e. $E_D$ is a closed set containing $D$ in its interior.  Fix any $D\in\D_F$ and choose any homeomorphism $h_D:D\to c_F(D)$. Further, we know that the closed sets $D,\partial_X{E_D}\subset E_D$ are disjoint. Consider a map from $D\cup\partial_X{E_D} $ to $ c_F(D)$ that equals $h_D$ on $D$ and that sends the whole set $\partial_X{E_D}$ to any fixed point in $c_F(D)$. Since $d$-cells are absolute retracts, such a map  can be extended to a map $e_D\in\C(E_D,c_F(D))$. Note that $c_F(D)\subset Y_F$ by the definitions of $\mathcal{C}_F$ and $Y_F=\bigcup \B_F$.

Further, there is a surjective map $q_F\in\LC(Q_F,Y_F)$ such that $q_F(\partial_X{Q_F})=f'(Q_F)$ and for every $D\in\D_F$ we have $q_F(E_D)=e_D(\partial_X E_D)$ by Lemma \ref{LCXY}, since the sets $\partial_X Q_F, E_D$ for $D\in\D_F$, are clearly proper, closed, as well as pairwise disjoint, and the corresponding restrictions of maps $f'$, $e_D$ are constant.

Having done this for every $F\in\F^M$, define $\D:=\bigcup_{F\in\F^M}\D_F$ and $g\in\C(X)$ by

   $$
    g(x):=
    \begin{cases}
        h_D(x);&x\in D,D\in\D,\\
        e_D(x);&x\in E_D\setminus D, D\in\D,\\
        q_F(x);&x\in Q_F\setminus\bigcup_{D\in\D_F}E_D, F\in\F^M,\\
        f'(x);&\text{otherwise}.
    \end{cases}
    $$

The resulting map $g:X\to X$ is continuous because all the partial maps are continuous, the interiors of their respective domains are disjoint and the boundary values agree.

This new map satisfies
\begin{eqnarray}
g|_{D}&=&h_D \qquad \text{for }D\in\D,\nonumber\\
g|_{X\setminus A}&=&f'|_{X\setminus A},\label{eq:g-properties}\\
g(F)&=&Y_F\qquad \text{for }F\in\F^M.\nonumber
\end{eqnarray}
In particular, $g(X)=X$ by \eqref{eq:selected-coverage}.

 \begin{claim}\label{clm:A}
$B_{\C(X)}(g,\xi)\subset B_{\C(X)}(f,\varepsilon)$.
\end{claim}
\begin{proofofclaim}
	For every $H'\in\H$, we have $\diam B_{H'}\leq\varepsilon/4$, which follows from \eqref{eq:target-interior} when $H'\in\H^M$, and if $H'\in\H\setminus\H^M$, then $B_{H'}=H'$ and so
	$$ \diam B_{H'}=\diam H'<\delta<\varepsilon/12. $$
	Fix $x\in A$ and choose $F\in\F^M$ containing $x$. Since $g(F)=Y_F=\bigcup\B_F$, there exists $H'\in\H$ such that $B_{H'}\in\B_F$ and $g(x)\in B_{H'}$. By the definition of $\B_F$,
	$$	\rho(B_{H'},f(F))<\varepsilon/4.$$
	Moreover, $\diam F<\xi\leq\delta$, so \eqref{eq:f-oscillation} gives $\diam f(F)<\varepsilon/12$. Therefore
	$$
	\begin{aligned}
		\rho(f(x),g(x))
		&\leq \diam f(F)+\rho(f(F),B_{H'})+\diam B_{H'}\\
		&<\varepsilon/12+\varepsilon/4+\varepsilon/4
		=7\varepsilon/12.
	\end{aligned}
	$$
	In the remaining case $x\notin A$, we have $g(x)=f'(x)$, and hence
	$$
	\rho(f(x),g(x))
	\leq\rho_\infty(f,f')<\varepsilon/4.
	$$
	Consequently, $\rho_\infty(f,g)\leq7\varepsilon/12$. For every $v\in B_{\C(X)}(g,\xi)$, we thus obtain
	$$
	\rho_\infty(f,v)
	\leq\rho_\infty(f,g)+\rho_\infty(g,v)
	<7\varepsilon/12+\xi
	<5\varepsilon/6<\varepsilon.
	$$
	This proves $B_{\C(X)}(g,\xi)\subset B_{\C(X)}(f,\varepsilon)$.
\end{proofofclaim}
\begin{claim}\label{clm:B}
Every $v\in B_{\C(X)}(g,\xi)$ satisfies $v(X\setminus A)\subset A$.
\end{claim}

 \begin{proofofclaim}
If $A=X$, there is nothing to prove, so assume otherwise, and observe that by \eqref{eq:M-properties} we have $X\setminus A\subset B_X(N,\delta)$ and by \eqref{eq:g-properties} we have $g|_{X\setminus A}=f'|_{X\setminus A}$. Thus \eqref{eq:exceptional-separation} gives
$$\rho(X\setminus A,g(X\setminus A))>\delta.$$
Since $\rho_\infty(v,g)<\xi \leq \delta$, a point of $X\setminus A$ cannot be mapped by $v$ into $X\setminus A$.
 \end{proofofclaim}

\begin{claim}\label{clm:keyproperty}
Let $F\in\F^M$, $H\in\H^M$  satisfy $\rho(B_{H},f(F))<\varepsilon/4$ and let $v\in B_{\C(X)}(g,\xi)$. Then $v(F)\supset H$.
\end{claim}

\begin{proofofclaim}
    For convenience, we briefly recall the relevant facts established during the construction: $\mathcal{C}_H$ is a family of $d$-cells in $X$ satisfying $H \subset \bigcup \mathcal{C}_H$. For $C\in\mathcal{C}_H$, we denote by $p_{C;H} \colon C \to X$ the inclusion and the constant $\eta_{C;H} > 0$ is such that every $\eta_{C;H}$-close perturbation of $p_{C;H}$ covers $H \cap C$. Furthermore, $\mathcal{D}_F$ is a family of $d$-cells in $F$ and $c_F \colon \mathcal{D}_F \to \mathcal{C}_F$ is a bijection. Finally, $\rho(B_H, f(F)) < \varepsilon/4$ implies $\mathcal{C}_H \subset \mathcal{C}_F$ by definition, and by construction, $g\vert{}_D$ takes the same values as the homeomorphism $h_D \colon D \to c_F(D)$ for every $D \in \mathcal{D}_F$.

    Fix an arbitrary $C\in \mathcal{C}_H$ and find $D\in\D_F$ such that $c_F(D)=C$. Then $v\circ h_D^{-1}\circ p_{C;H}:C\to X$ is well-defined and
$$
\begin{aligned}
	\rho_\infty(v\circ h_D^{-1}\circ p_{C;H},p_{C;H})
	&=\max_{z\in C}
	\rho\bigl(v(h_D^{-1}(p_{C;H}(z))),p_{C;H}(z)\bigr)\\
    &=\max_{z\in C}
	\rho\bigl(v(h_D^{-1}(p_{C;H}(z))),h_D(h_D^{-1}(p_{C;H}(z)))\bigr)\\
	&=\max_{x\in D}
	\rho(v(x),h_D(x))\\
	&\leq\rho_\infty(v,g)<\xi.\end{aligned}
$$

Thus by \eqref{eq:xi-before-cells}
$$
H\cap C\subset (v\circ h_D^{-1}\circ p_{C;H})(C)=v(D)\subset v(\bigcup \D_F).
$$
Since $C\in \mathcal{C}_H$ was arbitrary, we obtain
$$
v(F)\supseteq v(\bigcup \D_F)\supseteq\bigcup_{C\in\mathcal{C}_H}(H\cap C)=H\cap \bigcup\mathcal{C}_H =H.
$$

\end{proofofclaim}

\begin{claim}\label{clm:D}
	For every $v\in B_{\C(X)}(g,\xi)\cap \Surj(X)$ and every $F\in\F^M\cup\H^M$, we have $v^{n_0+1}(F)=X$. In particular,$B_{\C(X)}(g,\xi)\cap \Surj(X)\subset G_n$.
\end{claim}

\begin{proofofclaim}
	Fix $v\in B_{\C(X)}(g,\xi)\cap \Surj(X)$. For $F\in\F^M$, $H\in\H^M$, if $a\in F$, $b\in H$ and $\rho(f(a),b)<\varepsilon/4$, then $\rho(B_{H},f(F))<\varepsilon/4$ and consequently $v(F)\supset H$ by Claim \ref{clm:keyproperty}. In particular, if $F\subset H'$ for $H'\in\H$, then $v(H')\supset H$.

	Fix $F\in\F^M$, $H\in\H^M$, $q\geq n_0$ and choose points $a\in F$ and $b\in H$. Claim~\ref{clm:C} joins them by a chain with $q$ jumps, with all the intermediate points belonging to $M$. Choose members of $\H^M$ containing these intermediate points. Each jump gives a covering inclusion, and hence $v^q(F)\supset H$. It follows that both $v^{n_0}(F)$ and $v^{n_0+1}(F)$ contain $A=\bigcup\H^M$. Surjectivity of $v$ and Claim~\ref{clm:B} give $v(A)\supset X\setminus A$ and therefore $v^{n_0+1}(F)=X$. Since $\F$ refines $\H$ and $\bigcup\H^M=\bigcup\F^M$, we obtain $v^{n_0+1}(H)=X$ for every $H\in\H^M$ as well.

	Fix $x$ such that $B_X(x,1/n)\subset\UM_d(X)$. Recall that $N=X\setminus\UM_d(X)$ and $X\setminus B_X(N,\delta)\subset M$. 	Since $\delta<1/n$, this implies
	$x\notin B_X(N,\delta)$, and hence $x\in M$. Choose $H\in\H$ containing $x$. Then $H\in\H^M$ and $H\subset B_X(x,1/n)$ since $\mesh\H<1/n$. By the first part of the claim,
	$$ v^{n_0+1}\bigl(B_X(x,1/n)\bigr)\supset v^{n_0+1}(H)=X,$$
 proving that $v\in G_n$.
\end{proofofclaim}

\begin{claim}\label{clm:mdim}
$B_{\C(X)}(g,\xi)\subset V_{s,j}$.
\end{claim}\nopagebreak

\begin{proofofclaim}
Let $v\in B_{\C(X)}(g,\xi)$ and put $H_{n_0}:=H_0$ and $P_{n_0,b}:=P_{0,b}$. For $0\leq i<n_0$ and $1\leq a\leq m$ we have $x_{i+1}\in H_{i+1}\subset B_{H_{i+1}}$ by \eqref{eq:target-interior} and $f(z_{i,a})\in f(K_i)\subset B_X(x_{i+1},\varepsilon/4)$, so
$$
\rho(B_{H_{i+1}},f(P_{i,a}))\leq\rho(x_{i+1},f(z_{i,a}))<\varepsilon/4.
$$
Claim~\ref{clm:keyproperty} therefore gives
\begin{equation}\label{eq:Pia-cover}
v(P_{i,a})\supset H_{i+1}\supset\bigcup_{b=1}^m P_{i+1,b}.
\end{equation}
Hence for every $\ell\in\N$ and every word $(w_0,\ldots,w_{\ell-1})\in\{1,\ldots,m\}^\ell$ there is a point
$$
x\in \bigcap_{i=0}^{\ell-1}v^{-i}(P_{i \bmod n_0,\,w_{i}}).
$$
Points given by distinct words are $(\ell,\eta)$-separated, since $\rho(P_{i,a},P_{i,b})>2\eta$ for $a\neq b$. Thus $s_{\ell}(\eta)\geq m^\ell$, so $h(v,\eta)\geq\log m\geq s|\log\eta|$ and $v\in V_{s,j}$.
\end{proofofclaim}

\begin{claim}\label{clm:E}
	$B_{\C(X)}(g,\xi)\cap\CT(X)\ne\emptyset$.
\end{claim}

\begin{proofofclaim}
	Since $g$ is surjective by \eqref{eq:g-properties}, there is a surjective $g''\in\LC(X)$ satisfying $\rho_\infty(g,g'')<\xi/8$ by Proposition~\ref{almostmanifold->LC}. Fix $F\in\F\setminus\F^M$ and let $H\in\H$ contain $F$. Then $H\notin\H^M$, as otherwise $F\subset\bigcup\H^M$. Since $\inter_X F\subset\inter_X H$ and $\inter_X H\cap H'=\emptyset$ for every $H'\in\H^M$ by Remark~\ref{rem:cover_disjoint_int}, we obtain $\inter_X F\subset X\setminus A$. Since $g''\in\LC(X)$, by Remark~\ref{rem:cover_disjoint_int} we can choose a Peano continuum $R_F\subset \inter_X F$ with nonempty interior such that $|g''(R_F)|=1$. By Claim \ref{clm:B} we have $g''(R_F)\subset g''(X\setminus A)\subset A=\bigcup\F^M$, thus we can find $F'\in\F^M$ such that $g''(R_F)\cap F'\ne \emptyset$. Then $g''(R_F)\cup F'=F'$ is a Peano continuum and thus there is a surjection $r_F\in\LC(R_F,F')$ satisfying $r_F(\partial_X{R_F})=g''(R_F)$ by Lemma~\ref{LCXY}.

	Define $g'$ to equal $r_F$ on each $R_F$ and $g''$ elsewhere, which by the construction gives a well-defined map $g'\in\LC(X)$ as the sets in $\F$ have pairwise disjoint interiors. Then $g'$ is onto and
    \begin{equation}\label{eq:thickening-error}
        \rho_\infty(g,g')\leq \rho_\infty(g,g'') + \rho_\infty(g'',g')\leq \xi/8+\mesh \F\leq \xi/4.
    \end{equation}

	Thus for every $F\in\F\setminus\F^M$ we have $g'(F)\supset F'$ for some $F'\in\F^M$. Further, for every $F\in\F^M$ we have $(g')^{n_0+1}(F)=X$ by Claim~\ref{clm:D} since $g'$ is surjective. Therefore  
	\begin{equation}\label{eq:common-covering-time}
		(g')^{n_0+2}(F)=X
	\end{equation}
	for every $F\in\F$.

	The map $g'$ belongs to $\LC(X)$, and $\F$ is a finite cover of $X$ by Peano continua with nonempty pairwise disjoint interiors. By \eqref{eq:common-covering-time}, every member of $\F$ covers $X$
	under the common iterate $(g')^{n_0+2}$. Thus \cite[Lemma~11]{chaospeanocontinua} applies and yields $q\in\LEO(X)$ with
	$$
	\rho_\infty(g',q)\leq 2\mesh\F<\xi/4.
	$$
	Together with \eqref{eq:thickening-error}, this gives
	$$
	\rho_\infty(g,q)
	\leq\rho_\infty(g,g')+\rho_\infty(g',q)
	<\xi/4+\xi/4=\xi/2<\xi.
	$$
	Since $\LEO(X)\subset\CT(X)$, Claim~\ref{clm:E} follows.
\end{proofofclaim}

Claims~\ref{clm:A}, \ref{clm:D}, {\ref{clm:mdim},} and~\ref{clm:E} establish \eqref{maincond:Gn-open}, because every chain transitive map is onto. This has the following consequences. The set $B_{\C(X)}(g,\xi)\cap\CT(X)$ is open in $\CT(X)$ and is contained in $G_n{\cap V_{s,j}}\cap\CT(X)$, so it is contained in $\inter_{\CT(X)}(G_n{\cap V_{s,j}}\cap\CT(X))$. It is also nonempty and meets $B_{\C(X)}(f,\varepsilon)$. As $f$ and $\varepsilon$ were arbitrary, the lemma is proved.
\end{proof}

We now have all of the tools to prove Theorem~\ref{thm:A}.

 \begin{proof}[Proof of Theorem~\ref{thm:A}]
 Let $X$ be an almost $d$-manifold. Every nonempty open $U\subset X$ contains a $d$-cell $K$, and we have $d=\dim K\leq\underline{\dim}_{\mathrm B}K\leq\underline{\dim}_{\mathrm B}U$ (see \cite[Theorem~2.34]{PesinClimenhaga2009}), hence $\alpha(X)\geq d$. Define $G_n$  and $V_{s,j}$ as in Lemma~\ref{intG_naredense}. Since $\CT(X)$ is a Baire space, that lemma shows that

$$\mathcal R:=\bigcap_{\substack{n\geq1\\s\in\Q\cap(0,\alpha(X))}} \inter_{\CT(X)}(G_n\cap V_{s,n}\cap\CT(X))$$
is a dense $G_\delta$ subset of $\CT(X)$.

	Let $f\in\mathcal R$ and let $U\subset X$ be nonempty and open. Since $\M_d(X)$ is open and dense, there are $x\in X$ and $n\in\N$ with
	$$ B_X(x,1/n)\subset U\cap \M_d(X)\subset\UM_d(X).$$
	As $f\in G_n$, some iterate of $f$ maps this ball, and hence $U$, onto $X$. Thus $\mathcal R\subset\LEO(X)$, which proves (1).

	For (2), let $f\in\mathcal R$. Since $f\in V_{s,n}$ for all $n\in\N$ and all rational $s\in(0,\alpha(X))$, we get $\overline{\mathrm{mdim}_{M}}(X,f)\geq\alpha(X)\geq d>0$, hence $\htop(f)=\infty$, since maps of finite entropy have zero metric mean dimension. This proves (2)(a). If $\alpha(X)=\overline{\dim}_{\mathrm B}X$, then $\overline{\mathrm{mdim}_{M}}(X,f)=\overline{\dim}_{\mathrm B}X=\alpha(X)$, because $\overline{\mathrm{mdim}_{M}}(X,f)\leq\overline{\dim}_{\mathrm B}X$ (see Section~\ref{sec:prelim}). This proves (2)(b). This completes the proof.
\end{proof}

In Theorem~\ref{thm:A}, $\alpha(X)$ cannot be replaced by $\underline{\dim}_{\mathrm B}X$. We give a convex metric on the Gehman dendrite $X$ with $\alpha(X)=1$ and $\underline{\dim}_{\mathrm B}X=\overline{\dim}_{\mathrm B}X=2$, and a nonempty open set of maps in $\CT(X)$ with upper metric mean dimension at most $3/2$.
\begin{exmp}\label{ex:dendrite-box-mdim}
Let $T_0$ be a single point, the root, let $T_1$ be  an arc consisting of two edges of level~$1$ intersecting at $T_0$, and for $k\geq2$ let $T_k$ be the finite tree obtained from $T_{k-1}$ by attaching two new edges, of level $k$, at each endpoint of $T_{k-1}$. We write $L_k=\End(T_k)$ for the set of $2^k$ vertices of level $k$. We view the Gehman dendrite $X$ as the closure of $\bigcup_kT_k$ (see \cite[Example~10.39]{nadler} and Figure~\ref{fig:Md_examples_d1}), and equip it with the convex metric in which edges of level $k$ have length $\eps_k:=2^{-k/2}$ and the distance of two points is the length of the unique arc joining them. By Theorem~\ref{thm:dendrite-equivalences}, $X$ is an almost $1$-manifold and $\UM_1(X)=X\setminus\End(X)$. The interior of an edge is open in $X$ and isometric to an open interval with standard arc-length metric, so $\alpha(X)=1$. For $p\in L_k$, let $X_p$ be the closure of the union of the two components of $X\setminus\{p\}$ not containing the root, that is, $p$ together with everything below $p$ in Figure~\ref{fig:Md_examples_d1}. Since $\eps_{k+j}=\eps_k\eps_j$, each such $X_p$ is a copy of $X$ with the metric multiplied by $\eps_k$, and $X=T_k\cup\bigcup_{p\in L_k}X_p$. Moreover, $\diam X=2\sum_{i\geq1}\eps_i=2(1+\sqrt2)<5$, so $\diam X_p<5\eps_k$.

Distinct points in $L_k$ are at distance at least $2\eps_k$, since the arc joining them contains two edges of level $k$, so $N(X,\eps_k)\geq|L_k|=2^k$. On the other hand, $X$ is covered by the $2^k$ sets $X_p$, $p\in L_k$, and by the edges of $T_k$ cut into arcs of length at most $\eps_k$. An edge of level $i\leq k$ gives at most $\eps_i/\eps_k+1=2^{(k-i)/2}+1$ such arcs, so there are at most $\sum_{i=1}^k2^i\bigl(2^{(k-i)/2}+1\bigr)<6\cdot2^k$ of them, and therefore $N(X,5\eps_k)<7\cdot2^k$. As $N(X,\cdot)$ is nonincreasing and $\eps_{k+1}/\eps_k=2^{-1/2}$, it follows that 
\begin{equation}
\label{eq:diam-B-X}
\underline{\dim}_{\mathrm B}X=\overline{\dim}_{\mathrm B}X=2.
\end{equation}

Apply the construction from the proof of Lemma~\ref{intG_naredense} to $X$ with $d=1$, $s=1/2$ and some $f\in\CT(X)$. It gives $g\in\C(X)$, $\xi>0$ and the compact set $A=\bigcup\H^M$ from \eqref{def:setA}, with the following properties:
\begin{enumerate}[(a)]
\item\label{con-exGeh-a} the set $\mathcal U:=B_{\C(X)}(g,\xi)\cap\CT(X)$ is open in $\CT(X)$ and, by Claim~\ref{clm:E}, nonempty;
\item\label{con-exGeh-b} $v(X\setminus A)\subset A$ for every $v\in\mathcal U$, by Claim~\ref{clm:B};
\item\label{con-exGeh-c} $A\subset T_k$ for some $k$, so $\overline{\dim}_{\mathrm B}A\leq1$.
\end{enumerate}
For \eqref{con-exGeh-c}, note that $A$ is a compact subset of $\UM_1(X)=X\setminus\End(X)$ by \eqref{eq:target-interior} and Remark~\ref{remark:open_Md}, so it has positive distance from $\End(X)$. Every point of $X\setminus T_k$ lies in some $X_p$ with $p\in L_k$, which contains endpoints of $X$ and has diameter less than $5\eps_k$. Hence $A\subset T_k$ for $k$ large enough.

Let $v\in\mathcal U$, $\eps>0$ and $r\in\N$. Fix covers $\mathcal V_A$ of $A$ and $\mathcal V_X$ of $X$ by $N(A,\eps)$ and $N(X,\eps)$ sets of diameter less than $\eps$. For $x\in X$ and $i<r$, let $a_i=0$ if $v^{2i}(x)\in A$. In the remaining case $v^{2i}(x)\in X\setminus A$, we have $v^{2i+1}(x)\in A$ by \eqref{con-exGeh-b}, and we then put $a_i=1$. The choice of $a_i$ in both cases ensures that $v^{2i+a_i}(x)\in A$. Choose $V_i\in\mathcal V_A$ containing $v^{2i+a_i}(x)$ and $W_i\in\mathcal V_X$ containing the other point $v^{2i+1-a_i}(x)$. Two points generating the same sequence $(a_i,V_i,W_i)_{i<r}$ are $\eps$-close at all iterations $t<2r$, so distinct points of a $(2r,\eps)$-separated set provide distinct sequences. This leads to the estimate $s_{2r}(\eps)\leq\bigl(2N(A,\eps)N(X,\eps)\bigr)^r$, and therefore
$$h(v,\eps)\leq\tfrac12\bigl(\log2+\log N(A,\eps)+\log N(X,\eps)\bigr).$$
Dividing by $|\log\eps|$ and letting $\eps\to0$, we obtain by \eqref{con-exGeh-c} and \eqref{eq:diam-B-X} that
$$\overline{\mathrm{mdim}_{M}}(X,v)\leq\tfrac12\bigl(\overline{\dim}_{\mathrm B}A+\overline{\dim}_{\mathrm B}X\bigr)\leq\tfrac32<2=\underline{\dim}_{\mathrm B}X.$$
Since every residual subset of the Baire space $\CT(X)$ meets $\mathcal U$, the inequality $\overline{\mathrm{mdim}_{M}}(X,v)\geq\underline{\dim}_{\mathrm B}X$ is not generic in $\CT(X)$.
\end{exmp}The inequality $\alpha(X)\geq d$ in Theorem~\ref{thm:A} can be strict, even when $X$ is a compact manifold with a convex metric.

\begin{exmp}\label{ex:heisenberg-mdim}
We first define a metric on $\mathbb R^3$. Consider a curve $\gamma\colon [0,1]\ni t\mapsto(x(t),y(t),z(t))\in\mathbb R^3$ which is absolutely continuous and call it horizontal if
$
z'(t)=\tfrac12\bigl(x(t)y'(t)-y(t)x'(t)\bigr)$ for almost every $t\in[0,1]$.
The length of the projection of $\gamma$ to the plane $t\mapsto(x(t),y(t))$ is given by the integral
$\int_0^1\sqrt{x'(t)^2+y'(t)^2}\,dt$.
The Carnot--Carath\'eodory distance $\rho_{\mathbb R^3}(p,q)$ is defined as the infimum of the lengths of projections of horizontal curves from $p$ to $q$ to the plane.
The metric $\rho_{\mathbb R^3}$ is convex \cite[Theorem~7.1.7(ii)]{LeDonne2025} and induces the Euclidean topology \cite[Theorem~4.1.8]{LeDonne2025}. There exists $c>0$ such that every ball of radius $r$ in the metric $\rho_{\mathbb R^3}$ has Lebesgue measure $cr^4$ \cite[Corollary~2.4.4]{LeDonne2025}. See \cite[Figure~2.8]{LeDonne2025} for the shape of these balls.

We endow $\R^3$ with the operation $*$ given by $g*h=\bigl(u+u',\,v+v',\,w+w'+\frac12(uv'-vu')\bigr)$ for $g=(u,v,w)$ and $h=(u',v',w')$, meaning $(\R^3, *)$ is the  Heisenberg group, with neutral element $(0,0,0)$ and inverse $g^{-1}=-g$ \cite[(2.9)]{LeDonne2025}.

For $g=(u,v,w)\in\mathbb R^3$ consider the function
$$ \tau_g(x,y,z)=\bigl(x+u,\,y+v,\,z+w+\tfrac12(uy-vx)\bigr). $$
It is elementary to check that if $\gamma$ is a horizontal curve then $\tau_g\circ \gamma$ is also a horizontal curve, and it has the same length as $\gamma$. This means that $\tau_g$ is an isometry of $(\mathbb R^3,\rho_{\mathbb R^3})$, but also $\tau_g^{-1}=\tau_{-g}$ and $\tau_g\circ\tau_h=\tau_{g*h}$ so we may view $\tau_g(h)=g*h$, that is $\tau_g$ is left multiplication by $g$ in the Heisenberg group.

Let $\Gamma=\mathbb Z\times\mathbb Z\times\frac12\mathbb Z$ and write $p\sim q$ if $q=\tau_g(p)$ for some $g\in\Gamma$. Then $\Gamma$ is a subgroup of the Heisenberg group, and $\sim$ is an equivalence relation, since $\Gamma$ is closed under $g\mapsto-g$ and under $*$, as $uv'-vu'\in\mathbb Z$. Let $X=\mathbb R^3/{\sim}$, which coincides with the left quotient $\Gamma\backslash\mathbb R^3$, and endow it with the metric $\rho_X([p],[q])=\min_{g\in\Gamma}\rho_{\mathbb R^3}(p,\tau_g(q))$. The minimum is attained, since each orbit $\Gamma q$ is closed and discrete, being a right translate of $\Gamma$, and closed $\rho_{\mathbb R^3}$-balls are compact by \cite[Theorem~7.1.7(iii)]{LeDonne2025}, so each such ball meets $\Gamma q$ in finitely many points.
The space $(X,\rho_X)$ is  a \emph{Heisenberg manifold}. By \cite[Proposition~6.3.4]{LeDonne2025}, $\rho_X$ induces the quotient topology. Every equivalence class has a representative in the compact set $[0,1]^2\times[0,\frac12]$, showing that $X$ is compact.

Since the action is free and each orbit is closed and discrete,
$$
\delta(p):=\inf_{g\in\Gamma\setminus\{0\}}\rho_{\mathbb R^3}(p,\tau_g(p))>0.
$$
The function $\delta$ is $\Gamma$-invariant, and it is $2$-Lipschitz since each $\tau_g$ is an isometry. It therefore descends to a positive continuous function on the compact space $X$ and has a positive minimum $r_0$. For $a,b\in \R^3$ in a ball of radius $r_0/4$, the minimum defining $\rho_X([a],[b])$ is attained at $g=0$, so the quotient map is an isometry on such balls. In particular, $X$ is a compact $3$-manifold. Moreover, a shortest curve between representatives $p,q$ with $\rho_X([p],[q])=\rho_{\mathbb R^3}(p,q)$ projects to a shortest curve in $X$, so $\rho_X$ is convex (see also \cite[Proposition~3.1.27]{LeDonne2025}).

By local isometry and the covering estimate in \cite[Corollary~2.4.5]{LeDonne2025},  which follows from this volume formula, since every ball of radius $r$ in $\mathbb R^3$ is the image of the unit ball under a map multiplying distances by $r$ \cite[Lemma~2.4.2 and Corollary~2.4.3]{LeDonne2025}, every sufficiently small ball in $X$ has box dimension $4$. Every nonempty open $U\subset X$ contains such a ball, and finitely many such balls cover $X$. Thus $\underline{\dim}_{\mathrm B}U=\overline{\dim}_{\mathrm B}U=4$ for every nonempty open $U\subset X$. Therefore $\alpha(X)=\overline{\dim}_{\mathrm B}X=4>3=\dim X$, and by Theorem~\ref{thm:A} a typical $f\in\CT(X)$ satisfies $\overline{\mathrm{mdim}_{M}}(X,f)=4$.
\end{exmp}

The analogue of the following proposition for $\C(I)$ appears in \cite[discussion following Theorem~C]{CarvalhoRodriguesVarandas22}.
\begin{prop}\label{prop:interval-mdim}
For $I=[0,1]$ with its usual metric, a typical $f\in\CT(I)$ satisfies
$$
\underline{\mathrm{mdim}_{M}}(I,f)=0,
\qquad
\overline{\mathrm{mdim}_{M}}(I,f)=1.
$$
\end{prop}
\begin{proof}
The second equality follows from Theorem~\ref{thm:A}. For the first, it suffices to show that for all $k,j\in\N$ the set
$$
W_{k,j}:=\bigl\{g\in\CT(I):\ h(g,\eps)<|\log\eps|/k\text{ for some }0<\eps<1/(j+1)\bigr\}
$$
contains a dense open subset of $\CT(I)$, since every $g\in\bigcap_{k,j}W_{k,j}$ satisfies $\underline{\mathrm{mdim}_{M}}(I,g)\leq1/k$ for all $k$. Piecewise affine exact maps are dense in $\CT(I)$ \cite[Theorem~3.1 and Lemma~4.4]{BCOTdensePer} and, being Lipschitz, have finite entropy \cite[Theorem~3.2.9]{KatokHasselblatt}, so it is enough to show that each such map $f$ has a neighbourhood contained in $W_{k,j}$. Choose $0<\eps<1/(j+1)$ with $\htop(f)<|\log\eps|/k$ and a finite open cover $\mathcal V$ of $I$ with $\mesh\mathcal V<\eps$, and denote by $h(g,\mathcal V)$ the entropy of $g$ with respect to $\mathcal V$ \cite[Chapter~7]{Walters1982}. Then $h(g,\eps)\leq h(g,\mathcal V)$ for every $g$, the function $g\mapsto h(g,\mathcal V)$ is upper semicontinuous, and $h(f,\mathcal V)\leq\htop(f)<|\log\eps|/k$. Hence $h(g,\eps)<|\log\eps|/k$ for all $g$ close to $f$.
\end{proof}

 \section*{Acknowledgements}

The authors thank Paulo Varandas for discussions and helpful comments on metric mean dimension. 

P. Oprocha and M. Kowalewski are grateful, respectively, to the University of Science and Technology of China (USTC) in Hefei and to Hebei Normal University for their hospitality and financial support during research stays, during which part of this work was done.

This research was partly supported by the project CZ.02.01.01/00/23\_021/0008759 supported by EU funds, through the Operational Programme Johannes Amos Comenius.

Research of K. Karasová was supported by the grant n. 129024 of the Charles University Grant Agency, by the grant GACR 24-10705S and by the Charles University project SVV-2025-260837.
 \bibliographystyle{plain}
\bibliography{references}
 \end{document}